\documentclass[11pt,letter]{amsart}
\usepackage{paralist, graphicx, verbatim,amsfonts}
\usepackage[margin=1in]{geometry}
\usepackage{tikz-cd}
\usetikzlibrary{calc}
\usepackage{iftex}
\usepackage{microtype}
\usepackage{upgreek}
\usepackage[mathscr]{euscript}
\usepackage{dutchcal}
\usepackage[shortlabels]{enumitem}

\usepackage[
    url=false, isbn=false, related=false,
    style=numeric, sorting=nyt, backref=false,
    backend=biber, maxnames=40, minnames=3,
    giveninits=true          
]{biblatex}
\usepackage[backend=biber]{biblatex}
\DeclareFieldFormat*{title}{#1}

\AtEveryBibitem{\clearfield{doi}\clearlist{language}}

\renewbibmacro{in:}{}

\ifPDFTeX
   \usepackage{fourier,amssymb}
   \PassOptionsToPackage{bibencoding=utf8, texencoding=ascii}{biblatex}
\newcommand{\eqdef}{\stackrel{\mathrm{def}}{=}}
\else
\usepackage{fourier-otf}
\fi

\usepackage[hidelinks]{hyperref} %
\usepackage{aliascnt}

\newtheorem{theorem}{Theorem}
\newaliascnt{corollary}{theorem}
\newtheorem{corollary}[corollary]{Corollary}
\aliascntresetthe{corollary}

\newaliascnt{proposition}{theorem}
\newtheorem{proposition}[proposition]{Proposition}
\aliascntresetthe{proposition}

\newaliascnt{claim}{theorem}

\aliascntresetthe{claim}

\newaliascnt{observation}{theorem}

\aliascntresetthe{observation}

\newaliascnt{lemma}{theorem}
\newtheorem{lemma}[lemma]{Lemma}
\aliascntresetthe{lemma}

\newaliascnt{conjecture}{theorem}

\aliascntresetthe{conjecture}

\theoremstyle{definition}

\newaliascnt{question}{theorem}

\aliascntresetthe{question}

\newaliascnt{definition}{theorem}
\newtheorem{definition}[definition]{Definition}
\aliascntresetthe{definition}

\newaliascnt{remark}{theorem}
\newtheorem{remark}[remark]{Remark}
\aliascntresetthe{remark}

\renewcommand*{\eqref}[1]{\hyperref[#1]{(\ref*{#1})}}

\newcommand{\R}{\mathbb R}
\newcommand{\C}{\mathbb C}

\newcommand{\N}{\mathbb{N}}
\newcommand{\Z}{\mathbb{Z}}
\newcommand{\e}{\varepsilon}

\renewcommand{\leq}{\leqslant}
\renewcommand{\geq}{\geqslant}
\newcommand{\MM}{\mathcal{M}}
\newcommand{\NN}{\mathcal{N}}

\renewcommand{\setminus}{\smallsetminus}

\renewcommand{\v}{\mathrm{v}}
\newcommand{\mb}{\mathbb}

\newcommand*\diff{\mathop{}\!\mathrm{d}}

\newcommand{\msf}{\mathsf}

\newcommand{\rKS}{\mathsf{rKS}}

\newcommand{\Tr}{\mathrm{tr}}

\newcommand{\grk}{{\mathrm{Gr}({\bf k})}}

\title{Metric reverse Kwapie\'n--Sch\"utt inequalities}

\author{Alexandros Eskenazis}
\address{(A.~E.)~Institut de Math\'ematiques  de Jussieu, Sorbonne Universit\'e, Paris, 75252, France}
\email{alexandros.eskenazis@imj-prg.fr}

\author{Miriam Gordin}
\address{(M.~G.)~Division of Applied Mathematics, Brown University, Providence, RI 02912, U.S.A.}
\email{miriam\_gordin@brown.edu}

\thanks{A.~E.~was supported by the European Research Council (ERC) under the European Union's Horizon Europe programme, through the Starting Grant DiAnQuGe (grant agreement No. 101221523).}

\begin{document}


\begin{abstract}
We introduce a new bi-Lipschitz invariant associated to a metric space $(\mathcal{M},d_{\mathcal{M}})$ called the $p$-reverse Kwapie\'n--Sch\"utt constant $\mathsf{rKS}_p(\mathcal{M})$ of $\mathcal{M}$ and prove that it is finite for $L_p$ spaces and the Schatten trace class $\mathsf{S}_p$, where $p\geq2$.  Using this functional inequality, we evaluate asymptotically the bi-Lipschitz distortion required to embed matrix grids $\{1,\ldots,m\}^{s\times n}$ equipped with the $\ell_1^s(\ell_\infty^n)$ norm into $L_p$ and $\mathsf{S}_p$.
\vspace{-6mm}
\end{abstract}

\maketitle

\bigskip

{\footnotesize


}


\section{Introduction} \label{sec:intro}

Let $(\MM,d_\MM)$ and $(\NN,d_\NN)$ be metric spaces. The \emph{bi-Lipschitz distortion} of $\MM$ into $\NN$  is the least constant $D\geq1$ for which there exists $r>0$ and a mapping $f:\MM\to\NN$ such that
\begin{equation}
    \forall \ x,y\in\MM,\qquad rd_\MM(x,y) \leq d_\NN\big( f(x),f(y)\big) \leq rD d_\MM(x,y).
\end{equation}
Throughout this paper,  this quantity shall be denoted by $c_\NN(\MM)$. Denote also by $\msf{S}_p$ the Schatten trace class, namely the vector space of all compact operators $M:\ell_2\to\ell_2$ for which the $p$-Schatten norm
\begin{equation}
\|M\|_{\msf{S}_p} \eqdef \bigg( \sum_{i=1}^\infty \sigma_i(M)^p\bigg)^{\frac1p} = \big( \mathrm{tr} (M^*M)^{\frac{p}{2}}\big)^\frac1p
\end{equation}
is finite, where $\sigma_1(M),\sigma_2(M),\ldots$ are the singular values of $M$. Finally, given a complex $s\times n$ matrix $A=(A_{jk})\in \C^{s\times n}$ and $a,b\in[1,\infty]$, its mixed $\ell_a^s(\ell_b^n)$ norm is given by
\begin{equation}
\|A\|_{\ell_a^s(\ell_b^n)} \eqdef \bigg( \sum_{j=1}^s \bigg( \sum_{k=1}^n |A_{jk}|^b \bigg)^{\frac{a}{b}}\bigg)^{\frac1a},
\end{equation}
with the obvious conventions when either $a$ or $b$ are infinite. 

The main geometric output of this work is the following asymptotic evaluation of the distortion required to embed matrix subgrids of $\ell_1^s(\ell_\infty^n)$ into $L_p$ and $\msf{S}_p$. For $m\in\N$, we denote by $[m] = \{1,\ldots,m\}$.

\begin{theorem} \label{thm:embed}
Fix $p\in[2,\infty)$. Then for every $m,s,n\in\N$, we have
\begin{equation} \label{eq:embed}
c_{L_p}\big( [m]^{s\times n}, \|\cdot\|_{\ell_1^s(\ell_\infty^n)}\big) \asymp_p c_{\msf{S}_p}\big( [m]^{s\times n}, \|\cdot\|_{\ell_1^s(\ell_\infty^n)}\big) \asymp_p  \min\big\{m\sqrt{s}, s^{1-\frac1p}n^{\frac1p}, \sqrt{sn}\big\}.
\end{equation}
\end{theorem}

The notation $\asymp_p$ denotes that these quantities are proportional up to multiplicative constants which depend only on $p$. Taking a limit as $m\to\infty$ in \eqref{eq:embed} and rescaling, Theorem \ref{thm:embed} readily implies that for $p\geq2$,
\begin{equation} \label{eq:embed-linear}
    c_{L_p}\big( \ell_1^s(\ell_\infty^n)\big) \asymp_p c_{\msf{S}_p}\big( \ell_1^s(\ell_\infty^n)\big)\asymp_p \min \big\{ s^{1-\frac1p}n^{\frac1p}, \sqrt{sn}\big\}.
\end{equation}
A standard differentiation argument \cite[Chapter~7]{BL00}, which shall be used repeatedly in the sequel, implies that the distortion of a finite-dimensional normed space into an $L_p$ space is always attained by linear operators.  In contrast, for the $L_2$-distortion of $ \ell_1^s(\ell_\infty^n)$, we have the exact formula
\begin{equation}
c_{L_2}\big( \ell_1^s(\ell_\infty^n)\big) = d_{BM}\big( \ell_1^s(\ell_\infty^n), \ell_2^{sn}\big) = \big\| \msf{id}: \ell_1^s(\ell_\infty^n) \to \ell_2^{sn} \big\| \cdot \big\| \msf{id}: \ell_2^{sn} \to \ell_1^s(\ell_\infty^n)  \big\|= \sqrt{sn}.
\end{equation}
Here, $d_{BM}$ denotes the Banach--Mazur distance \cite{TJ89} and the second equality is a consequence of a theorem of Benyamini and Gordon \cite{BG81} (see also \cite{GKM66a} and \cite[Proposition~16.4]{TJ89}), showing that the identity attains the distance to Hilbert space for spaces with \emph{enough symmetries} in the sense of \cite{GG71} (see also \cite{GKM66b}). Despite this classical result in the Hilbertian case, the asymptotics \eqref{eq:embed-linear} of the \emph{linear} distortion following from Theorem \ref{thm:embed} appear to be new when $p>2$, as is the bi-Lipschitz distortion \eqref{eq:embed} for $p\geq2$ and $m<\infty$.

The main technical result allowing us to prove Theorem \ref{thm:embed}  is the following functional inequality for $\msf{S}_p$-valued functions (thus, in particular, for $L_p$-valued functions as $\ell_p$ embeds isometrically into $\msf{S}_p$ as the subspace of diagonal operators and $L_p$ is finitely representable into $\ell_p$, see \cite[Proposition~12.1.8]{AK16}).

\begin{theorem} \label{thm:rKS}
Fix $p\geq2$. For any $m,s,n\in\N$ with $m\geq\min\big\{s^{\frac12-\frac1p}n^{\frac1p},\sqrt{n}\big\}$, every $f:\Z_{8m}^{s\times n} \to \msf{S}_p$ satisfies
\begin{equation} \label{eq:rKS}
\mb{E} \bigg\| f\Big(x+4m \sum_{j=1}^s e_{j k_j}\Big) - f(x) \bigg\|_{\msf{S}_p}^p \lesssim_p m^p \Big( \frac1n + \frac{s^{\frac{p}{2}-1}}{n^{\frac{p}{2}}} \Big) \sum_{j=1}^s \mb{E} \bigg\| f\Big(x+\sum_{k=1}^n \delta_k e_{jk}\Big)-f(x)\bigg\|_{\msf{S}_p}^p.
\end{equation}
Here $e_{jk}$ are the coordinate vectors in $\Z_{8m}^{s\times n}$ and the expectations are with respect to $x\in\Z_{8m}^{s\times n}$, $\delta\in\{-1,1\}^n$ and mappings ${\bf k}:[s]\to[n]$, where $k_j = {\bf k}(j)$, all being uniform and independent of each other.
\end{theorem}

\noindent {\bf Notational conventions.} Unless otherwise specified,  all expectations are with respect to random vectors $\e, \delta \in\{-1,1\}^{n_1}$, $x\in\Z_{n_2}^{n_3\times n_4}$ and ${\bf k}:[n_5]\to[n_6]$ for various choices of $n_i\in\N$, all  chosen uniformly and independently of each other. We shall also always denote by $k_j = {\bf k}(j)$.


\subsection{Linear and metric invariants via the Ribe program} 

The functional inequality \eqref{eq:rKS} is a new bi-Lipschitz invariant which can be defined for arbitrary metric spaces (see Definition \ref{def:rKS}). To contextualize Theorem \ref{thm:rKS}, we shall place it in the context of the \emph{Ribe program} (see, e.g., \cite{Nao12,Bal13,Ost13,BJ16,Ost16,Nao18,Esk22,BE26}), a far-reaching network of analogies between the local theories of metric spaces and normed spaces.


\subsubsection{Type and cotype} A normed space $(X,\|\cdot\|_X)$ has \emph{Rademacher type} $p\in[1,2]$ and \emph{Rademacher cotype} $q\in[2,\infty]$ if there exist constants $C, T >0$ such that for every $n\in\N$ and all vectors $\v_1,\ldots,\v_n \in X$,
\begin{equation} \label{eq:type-cotype}
    \frac{1}{C} \bigg(\sum_{i=1}^n \|\v_i\|_X^q\bigg)^{1/q} \leq \mb{E} \Big\| \sum_{i=1}^n \e_i \v_i\Big\|_X \leq T\bigg(\sum_{i=1}^n \|\v_i\|_X^p\bigg)^{1/p},
\end{equation}
where the expectation is with respect to $\e\in\{-1,1\}^n$ chosen uniformly at random. We will denote the least such constants by $T_p(X)$ and $C_q(X)$ respectively. A standard differentiation argument \cite[Chapter~7]{BL00} combined with a computation using the definitions \eqref{eq:type-cotype} shows that if $T:\ell_1^n\to X$ and $S:\ell_\infty^n\to X$ are injective linear operators, then we have the distortion bounds
\begin{equation} \label{eq:dist-type}
c_X(\ell_1^n) = \inf_T \|T\| \|T^{-1}\| \geq \sup_{p\in[1,2]}\frac{n^{1-\frac1p}}{T_p(X)} \qquad \mbox{and} \qquad c_X(\ell_\infty^n)= \inf_S \|S\| \|S^{-1}\| \geq \sup_{q\in[2,\infty]}\frac{n^{\frac1q}}{C_q(X)}.
\end{equation}
In other words nontrivial type $p>1$ and nontrivial cotype $q<\infty$ are obstructions to embeddings of $\ell_1^n$ and $\ell_\infty^n$ respectively. Moreover, when $X$ is an infinite-dimensional $L_r(\mu)$ space, both bounds are attained. 

Rademacher type and cotype are very efficient tools for computing the distortion of $\ell_1^n$ and $\ell_\infty^n$, as also shown a posteriori by the Maurey--Pisier theorem \cite{MP76}. Yet, their linear nature renders them inapplicable when evaluating the distortion $c_X(\mathcal{S})$, where $\mathcal S \subset \ell_1^n$ or $\mathcal S \subset \ell_\infty^n$ is a nonlinear subset (e.g.~discrete). To this end, \emph{metric} notions of type and cotype \cite{Enf69a,Enf69b,Enf70,Enf76,Gro83,BMW86,Pis86,MN07,MN08} have been developed as integral parts of the Ribe program. For instance, we say that a metric space $(\MM,d_\MM)$ has \emph{Enflo type} $p\in(0,\infty)$ if there exists $\tau>0$ such that for any $n\in\N$, every function $f:\{-1,1\}^n\to \MM$ satisfies
\begin{equation} \label{eq:enflo}
\Big(\mb{E} d_\MM\big( f(\e), f(-\e)\big)^p \Big)^{1/p} \leq \tau \bigg( \sum_{i=1}^n \mb{E} d_\MM \big( f(\e), f(\e_1,\ldots,\e_{i-1},-\e_i,\e_{i+1},\ldots,\e_n)\big)^p \bigg)^{1/p},
\end{equation}
where the expectations are with respect to $\e\in\{-1,1\}^n$ chosen uniformly at random. If we denote by $\tau_p(\MM)$ the least constant $\tau$ in \eqref{eq:enflo}, a direct computation using \eqref{eq:enflo} shows that
\begin{equation}
    c_\MM\big(\{-1,1\}^n,\|\cdot\|_{\ell_1^n}\big) \geq \sup_{p\in[1,2]} \frac{n^{1-\frac1p}}{\tau_p(\MM)},
\end{equation}
which is a discrete analogue of \eqref{eq:dist-type}. The remarkable property that Enflo type $p$ and Rademacher type $p$ coincide for normed spaces was proven by Ivanisvili, van Handel and Volberg in \cite{IvHV20}.

Defining a metric notion of cotype is much more delicate, as a mere reversal of the Enflo type inequality \eqref{eq:enflo} cannot hold for any metric space with at least two points. Following Mendel and Naor \cite{MN08}, we say that a metric space $(\MM,d_\MM)$ has \emph{metric cotype $q\in(0,\infty)$} if there exists a constant $\Gamma>0$ such that for any $n\in\N$, there exists $m=m(n,\MM)\in\N$ for which every function $f:\Z_{2m}^n\to\MM$ satisfies
\begin{equation} \label{eq:mcotype}
\Bigg(\sum_{i=1}^n \mb{E} d_\MM \big(f(x+me_i),f(x)\big)^q\Bigg)^{1/q} \leq \Gamma m \Big( \mb{E} d_\MM\big(f(x+\e),f(x)\big)^q \Big)^{1/q},
\end{equation}
where the expectations are with respect to $(x,\e)\in\Z_{2m}^n\times \{-1,1\}^n$ chosen uniformly at random. Direct computation using inequality \eqref{eq:mcotype} again shows that
\begin{equation}
    \forall \ m\geq m(n,\MM),\qquad c_\MM\big( [8m]^{2n}, \|\cdot\|_{\ell_\infty^n}\big) \gtrsim \frac{n^{\frac1q}}{\Gamma}.
\end{equation}
The equivalence of Rademacher cotype $q$ and metric cotype $q$ was proven in \cite{MN08} (see also \cite{GMN11,Men26}).


\subsubsection{Kwapie\'n--Sch\"utt inequalities} 

Understanding the nonembeddability of test spaces other than $\ell_1^n$ and $\ell_\infty^n$ into desired targets often requires the development of new invariants beyond type and cotype. The classical work \cite{KS89} of Kwapie\'n and Sch\"utt investigates the nonembeddability of matrix spaces into $L_1$ (or, more generally, $L_p$ for $p\in[1,2]$). More specifically, in \cite[Corollary~3.4]{KS89}, the authors used a combinatorial inequality of \cite{KS85} to derive the following geometric statement: for every $a\geq1$, we have
\begin{equation} \label{eq:KS-dist}
c_{L_1} \big(\ell_a^n(\ell_1^n)\big) = \inf_{T} \big\{ \|T\| \|T^{-1}\|: \ T:\ell_a^n(\ell_1^n)\to L_1 \ \mbox{injective}\big\} \asymp n^{1-\frac1a},
\end{equation}
where the first equality follows again by differentiation and the fact that $L_1^{**}$ is an $L_1(\mu)$ space. In particular, $c_{L_1}(\ell_\infty^n(\ell_1^n))\asymp n$. The geometric result \eqref{eq:KS-dist} is a consequence of the so-called \emph{KS inequality}, also proven in \cite{KS89}. This asserts that for every $n\in\N$ and every vectors $\{\v_{jk}\}_{j,k=1,\ldots,n} \subset L_1$, we have
\begin{equation} \label{eq:KS-perm}
 \frac{1}{n} \sum_{j=1}^n \mb{E}\Big\| \sum_{k=1}^n \delta_k \v_{jk}\Big\|_{L_1} \lesssim \mb{E} \Big\| \sum_{j=1}^n \e_j \v_{j\pi_j} \Big\|_{L_1},
\end{equation}
where the expectations are with respect to $\e,\delta \in\{-1,1\}^n$ and permutations $\pi$ of $[n]$, all chosen uniformly at random.  Just as type and cotype are one-sided variants of the parallelogram law, the KS inequality \eqref{eq:KS-perm} is also a one-sided variant of a Hilbertian identity: for every $n\in\N$ and vectors $\{\v_{jk}\}_{j,k=1,\ldots,n} \subset \ell_2$,
\begin{equation} 
\mb{E} \Big\| \sum_{j=1}^s \e_j \v_{j\pi_j} \Big\|_{\ell_2}^2 = \frac{1}{n} \sum_{j=1}^n \sum_{k=1}^n \|\v_k\|_{\ell_2}^2 = \frac{1}{n} \sum_{j=1}^s \mb{E}\Big\| \sum_{k=1}^n \delta_k \v_{jk}\Big\|_{\ell_2}^2.
\end{equation}

In \cite{NS16-KS}, Naor and Schechtman investigated metric versions of the KS inequality \eqref{eq:KS-perm}. Their main result, the so-called \emph{metric KS inequality}, asserts that for every $n\in\N$, every function $f:\mb{Z}_2^{n\times n} \to L_1$ satisfies
\begin{equation} \label{eq:mKS}
\frac{1}{n} \sum_{j=1}^n \bigg\| f\Big(x+\sum_{k=1}^n e_{jk}\Big)-f(x)\bigg\|_{L_1} \lesssim \mb{E} \bigg\| f\Big(x+ \sum_{j=1}^n e_{j k_j}\Big) - f(x) \bigg\|_{L_1},
\end{equation}
where the expectations are with respect to $\e,\delta\in\mb{Z}_2^n$ and mappings ${\bf k}:[n]\to[n]$, chosen uniformly and independently of each other. Observe that \eqref{eq:mKS} differs from the linear inequality \eqref{eq:KS-perm} in that the average on the latter is over all mappings ${\bf k}:[n]\to[n]$ and not just permutations. A direct computation using \eqref{eq:mKS} after identifying $\mb{Z}_2$ with $\{-1,1\}$ implies the following nonlinear version of \eqref{eq:KS-dist}: for every $a\geq1$,
\begin{equation}
c_{L_1}\big( \{-1,1\}^{n\times n}, \|\cdot\|_{\ell_a^n(\ell_1^n)} \big) \asymp n^{1-\frac1a}.
\end{equation}
Unlike other steps of the Ribe program, Naor and Schechtman's elegant proof of the metric KS inequality does not use the linear inequality \eqref{eq:KS-perm} as a black box and instead proves \eqref{eq:mKS} directly using the classical fact \cite{Sch38,BDCK66} that the $\frac12$-snowflake of $L_1$ embeds isometrically into $L_2$ combined with a spectral argument.


\subsubsection{Reverse Kwapie\'n--Sch\"utt inequalities}

In the sequel, we shall also consider non-square matrices, as this better elucidates the new invariant's place within the Ribe program (see, e.g., Proposition \ref{prop:type-cotype}). The metric inequality \eqref{eq:rKS} is of dual nature to the metric KS inequality \eqref{eq:mKS}. We give the following definition.

\begin{definition} \label{def:rKS}
Fix $p,\Gamma\in(0,\infty)$. A space $(\MM,d_\MM)$ is a \emph{reverse KS}$_p$ metric space with constant $\Gamma>0$ if for any $s,n\in\N$, there exists $m\in\N$ such that every function $f:\Z_{2m}^{s\times n} \to \MM$ satisfies
\begin{equation} \label{eq:rKS-def}
\mb{E} d_\MM\bigg(f\Big(x+m \sum_{j=1}^s e_{j k_j}\Big) - f(x) \bigg)^p \leq (\Gamma m)^p \Big( \frac1n + \frac{s^{\frac{p}{2}-1}}{n^{\frac{p}{2}}} \Big) \sum_{j=1}^s \mb{E} d_\MM\bigg( f\Big(x+\sum_{k=1}^n \delta_k e_{jk}\Big)-f(x)\bigg)^p,
\end{equation}
where the expectations are with respect to $x\in\Z_{2m}^{s\times n}$, $\delta\in\{-1,1\}^n$ and mappings ${\bf k}:[s]\to[n]$, where $k_j = {\bf k}(j)$, all being uniform and independent of each other. The least such $\Gamma$ is denoted by $\rKS_p(\MM)$.
\end{definition}

Like the case of Enflo type \eqref{eq:enflo} and metric cotype \eqref{eq:mcotype}, a mere reversal of \eqref{eq:mKS} without the introduction of the \emph{scaling parameter} $m$ fails even for scalar-valued functions. In fact, we will prove below (see Proposition \ref{prop:scaling}) that the lower bound  $m\geq\max\big\{s^{\frac12-\frac1p}n^{\frac1p},\sqrt{n}\big\}$ of Theorem \ref{thm:rKS} is optimal in terms of both $s$ and $n$.

Unlike many previous contributions in the Ribe program \cite{BMW86,Pis86,MN07,MN08,LNP09,NS16-Xp,NS16-KS,Nao16,EMN26,NS26,EN26}, in which metric invariants were designed as extensions of classical notions from the linear theory, the Banach space property underpinning Theorems \ref{thm:embed} and \ref{thm:rKS} was missing from the literature. Concretely, a space  $(X,\|\cdot\|_X)$ is called a \emph{reverse KS$_p$} normed space if for every $s,n\in\N$ and every $\{\v_{jk}\}_{\substack{j=1,\ldots,s\\ k=1,\ldots,n}} \subset X$,
\begin{equation}  \label{eq:rKS-lin}
\mb{E} \Big\| \sum_{j=1}^s \e_j \v_{jk_j} \Big\|_{X}^p \lesssim_X \Big( \frac1n + \frac{s^{\frac{p}{2}-1}}{n^{\frac{p}{2}}} \Big)\sum_{j=1}^s \mb{E}\Big\| \sum_{k=1}^n \delta_k \v_{jk}\Big\|_{X}^p,
\end{equation}
where the expectations are with respect to $\e\in\{-1,1\}^s$, $\delta\in\{-1,1\}^n$ and mappings ${\bf k}:[s]\to[n]$, where $k_j = {\bf k}(j)$, all being uniform and independent of each other. The fact that $L_p$ and $\msf{S}_p$ satisfy \eqref{eq:rKS-lin} is a crucial step in the proof of Theorem \ref{thm:rKS} and shall be proven separately in Sections \ref{sec:2} and \ref{sec:3} respectively. 

The reverse KS$_p$ inequality \eqref{eq:rKS-lin} for norms has the following relation with Rademacher type and cotype.

\begin{proposition} \label{prop:type-cotype}
Fix $p\in[2,\infty)$. 
\begin{enumerate}
\item[{\bf(i)}] Every reverse KS$_p$ normed space has type 2 and cotype $p$. In particular,  a space is is reverse KS$_2$ space if and only if it is isomorphic to a Hilbert space. 
\item[{\bf(ii)}] On the other hand, if $p>2$, the space $\ell_2(\ell_p)$ has type 2 and cotype $p$ but is not a reverse KS$_p$ space.
\end{enumerate}
\end{proposition}


\subsection{About the proof}

Even for $L_p$-valued functions, the proof of the metric reverse KS inequality \eqref{eq:rKS} differs substantially from Naor and Schechtman's strategy for the metric (forward) KS inequality \eqref{eq:mKS} in $L_1$. The reason is that $L_p$ does not admit a uniform embedding into $L_2$ for $p>2$ \cite{AMM85,Kal85}, and thus there is no feasible reduction to the Hilbertial case. Instead, we shall use a Fourier analytic technique called \emph{smoothing and approximation} which has been central in many important steps of the Ribe program \cite{MN07,MN08,GMN11,NS16-Xp,Nao16,NS26,EN26}. Roughly speaking, the method amounts to replacing the function $f$ in \eqref{eq:rKS} with the action $\mathcal{A}f$ of some averaging operator $\mathcal{A}$ applied to $f$. As it turns out, these functions satisfy approximate versions of the continuous chain rule
\begin{equation}
\frac{\diff}{\diff t}\Bigg|_{t=0} g(x+t\xi)  = \sum_{i=1}^n \xi_i \partial_i g(x),
\end{equation}
which allows for the application of the linear property \eqref{eq:rKS-lin} after the error terms have been controlled.

The closest precursor to our argument is Naor's proof \cite{Nao16} of the sharp metric $X_p$ inequality, where an approximate chain rule on the discrete torus was ingeniously derived from Lust-Piquard's deep Riesz transform inequalities on the hypercube \cite{LP98,BELP08}. The argument was then completed by a control of the approximation errors via elementary convexity and the triangle inequality. Several technical differences aside, the conceptual point where our proof departs from that of \cite{Nao16} is that a mere control of the approximation error using the triangle inequality yields a suboptimal scaling parameter in Theorem \ref{thm:rKS} and thereby non-matching upper and lower bounds for the distortions in Theorem \ref{thm:embed}. Instead, the fact that the mapping ${\bf k}:[s]\to[n]$ is chosen uniformly at random allows for a martingale argument which provides better control using the uniform smoothness of the target \cite{Tom74,Pis75,BCL94}. 


\subsection{Beyond symmetric structures?} 

The metric $X_p$ inequality of \cite{NS16-Xp,Nao16} was designed to quantify the metric nonembeddability of subsets of $L_q$ into $L_p$ in the range $2<q<p$, where type and cotype give no obstruction. It is inspired by the profound work of Johnson, Maurey, Schechtman and Tzafriri \cite{JMST79}, who used probabilistic inequalities to classify (up to isomorphism) all the finite symmetric bases in $L_p$, that is, all sequences $\{x_i\}_{i=1}^m$ such that for every permutation $\pi$ of $[m]$ and every $\e\in\{-1,1\}^m$,
\begin{equation}
\forall \ a\in\R^m,\qquad \Big\| \sum_{i=1}^m \e_i a_i x_{\pi(i)} \Big\|_{L_p} \leq K \Big\| \sum_{i=1}^m a_i x_{i} \Big\|_{L_p},
\end{equation}
where $K$ is a universal constant. A careful optimization over those bases from \cite{FJS88}, relying partly on a computation from \cite{GPP80}, then yields the sharp asymptotics for the linear distortion $c_{L_p}(\ell_q^n)$ in this range.

The norm of the mixed space $\ell_1^n(\ell_\infty^n)$ is invariant under signed permutations of the blocks and signed permutations within each row, rather than fully symmetric (see also Section \ref{sec:1symm}), so the classification of \cite{JMST79} does not apply. However, this space has enough symmetries in the sense of Garling and Gordon \cite{GG71}, and it would be interesting to classify the finite basic sequences in $L_p$ with this block symmetric structure. Other aspects of the geometry of mixed $\ell_p$ spaces has been studied considerably in functional analysis, including their embeddings into Lebesgue spaces \cite{Ros70,JMST79,RS88,KS89}, their subspaces \cite{Ray85a,Ray85b,Ray92}, their lattice structure \cite{HR07}, their volumetric properties \cite{Sch82,KV17} and their (non-)isomorphism \cite{CM11,AA15,AB26}.


\subsection*{Organization of the paper} Section \ref{sec:2} contains the analytic and probabilistic preliminaries which are needed for the proof of Theorem \ref{thm:rKS}. Section \ref{sec:3} contains the proof of the linear counterpart of \eqref{eq:rKS} in $\msf{S}_p$, whereas Section \ref{sec:4} is dedicated to the proof of Theorem \ref{thm:rKS}. Section \ref{sec:5} contains the  proof of the nonembeddability Theorem \ref{thm:embed} and some generalizations, along with the proof of Proposition \ref{prop:type-cotype}.


\subsection*{Disclosure of AI usage} AI was not used in any way during the preparation of this article.


\subsection*{Acknowledgements} We are grateful to Carsten Sch\"utt for many helpful discussions.


\section{Preliminaries} \label{sec:2}

This section contains the probabilistic and analytic background for the proof of Theorem \ref{thm:rKS}.


\subsection{Rosenthal's inequality}

Our proof of the reverse Kwapie\'n--Sch\"utt inequality for $p \geq 2$ relies on Rosenthal's inequality \cite{Ros70}, a two-sided bound on the moments of sums of independent symmetric random variables. We state here the version of Johnson, Schechtman and Zinn \cite{JSZ85} with improved dependence on $p$ (see also \cite{Ute85,IS97,FHJSZ97} for the optimal constants). This asserts that for $X_1, \dots, X_m$ independent symmetric random variables with finite $p$-th moments, where $p \geq 2$, we have
\begin{equation}   \label{eq:rosenthal}
\max \left\{ \bigg(\sum_{i=1}^{m} \left\| X_i\right\|_p^p\bigg)^\frac{1}{p}, \bigg(\sum_{i=1}^{m} \left\| X_i\right\|_2^2\bigg)^\frac{1}{2}\right\} \leq  \bigg\| \sum_{i=1}^{m} X_i\bigg\|_p \lesssim \frac{p}{{\log p}} \max \left\{ \bigg(\sum_{i=1}^{m} \left\| X_i\right\|_p^p\bigg)^\frac{1}{p}, \bigg(\sum_{i=1}^{m} \left\| X_i\right\|_2^2\bigg)^\frac{1}{2} \right\}.
\end{equation}
Rosenthal's inequality was used in \cite{Ros70} to construct a new complemented subspace $X_p$ of $L_p$, and further played a crucial role in the subsequent classification of symmetric structures in \cite{JMST79}. The linear reverse Kwapie\'n--Sch\"utt inequality in $L_p$ is an almost immediate consequence of \eqref{eq:rosenthal}.

\begin{proposition} \label{prop:use-Ros}
For $p\geq2$, $L_p$ is a reverse KS$_p$ normed space in the sense of \eqref{eq:rKS-lin}.
\end{proposition}

\begin{proof}
We will prove that for every $\{\v_{jk}\}_{\substack{j=1,\ldots,s\\ k=1,\ldots,n}}$ in $L_p$,  we have
\begin{equation}
\mb{E} \Big\| \sum_{j=1}^s \e_j \v_{jk_j} \Big\|_{L_p}^p \lesssim_p \Big( \frac1n + \frac{s^{\frac{p}{2}-1}}{n^{\frac{p}{2}}} \Big) \sum_{j=1}^s \mb{E}\Big\| \sum_{k=1}^n \delta_k \v_{jk}\Big\|_{L_p}^p.
\end{equation}
As both sides of the inequality involve $L_p$ norms of linear combinations of the functions $\v_{jk}$ raised to the power $p$, it suffices to prove the corresponding pointwise inequality, when $\v_{jk} = z_{jk} \in \C$ are scalars. 

Consider the symmetric random variables $\{X_j = \e_j z_{jk_j}\}_{j=1}^s$ on the underlying probability space consisting of all $(\e, {\bf k}) \in \{-1,1\}^s \times [n]^{[s]}$, equipped with the uniform measure. \mbox{Rosenthal's inequality \eqref{eq:rosenthal} gives}
  \begin{equation*}
  \begin{split}
  \mathbb E \bigg|\sum_{j=1}^s \varepsilon_j z_{jk_j}\bigg|^p = \mb{E}\bigg| \sum_{j=1}^s X_j \bigg|^p 
 &\lesssim_p  \sum_{j=1}^s \mathbb E \big| \varepsilon_j z_{jk_j}\big|^p + {\left(\sum_{j=1}^s \mathbb{E} \big| \varepsilon_j z_{jk_j}\big|^2\right)\!}^{\frac{p}{2}}  = \frac{1}{n}\sum_{j=1}^s \sum_{k=1}^n \left|  z_{jk}\right|^p + {\left(\frac{1}{n}\sum_{j=1}^s \sum_{k=1}^n  \left|  z_{jk}\right|^2\right)\!}^{\frac{p}{2}}.
  \end{split}
  \end{equation*}
By the (elementary) lower bound of Rosenthal's inequality, the first term satisfies
\begin{equation}
  \frac{1}{n}\sum_{j=1}^s \sum_{k=1}^n \left|  z_{jk}\right|^p \leq 
\frac{1}{n}\sum_{j=1}^s \mathbb E \bigg|\sum_{k=1}^n \delta_k z_{jk}\bigg|^p.
\end{equation}
Furthermore, combining H\"older's inequality and Jensen's inequality, we can bound the second term as
\begin{equation}
{\left(\frac{1}{n}\sum_{j=1}^s \sum_{k=1}^n  \left|  z_{jk}\right|^2\right)\!}^{\frac{p}{2}}
\leq   \frac{s^{\frac{p}{2}-1}}{n^{\frac{p}{2}}} \sum_{j=1}^s {\left(  \sum_{k=1}^n  \left|  z_{jk}\right|^2\right)\!}^{\frac{p}{2}} =   \frac{s^{\frac{p}{2}-1}}{n^{\frac{p}{2}}} \sum_{j=1}^s {\left(  \mb{E}\bigg| \sum_{k=1}^n \delta_k z_{jk}\bigg|^2\right)\!}^{\frac{p}{2}} \leq  \frac{s^{\frac{p}{2}-1}}{n^{\frac{p}{2}}} \sum_{j=1}^s \mb{E}\bigg| \sum_{k=1}^n \delta_k z_{jk}\bigg|^p.
\end{equation}
  Combining these estimates proves the desired inequality.
\end{proof}


\subsection{Matrix inequalities}

Proving the analogue of Proposition \ref{prop:use-Ros} for the Schatten class $\msf{S}_p$ requires some additional tools from noncommutative analysis, starting with Lust-Piquard's noncommutative Khintchine inequality \cite{LP86}. For $p\geq2$, this asserts that for every sequence $A_1,\ldots,A_m \in\C^{d\times d}$,
\begin{equation} \label{eq:ncK}
\bigg(\mb{E} \bigg\| \sum_{i=1}^m \e_i A_i \bigg\|_{\msf{S}_p}^p \bigg)^{\frac1p} \lesssim \sqrt{p}\  \max\left\{ \bigg(\mathrm{tr}\Big( \sum_{i=1}^m A_i^\ast A_i \Big)^{\frac{p}{2}} \bigg)^{\frac1p}, \bigg(\mathrm{tr}\Big( \sum_{i=1}^m A_i A_i^\ast \Big)^{\frac{p}{2}} \bigg)^{\frac1p} \right\},
\end{equation}
where the improved dependence on $p$ appears in \cite{LPP91}. The reverse also holds with constant 1.

Moreover, we will use the following 2-point inequality for matrices proven by Naor and Schechtman in \cite[Corollary~7.9]{NS16-Xp}. Fix $q\geq1$ and let $r=\max\{q-2,0\}$. Then, for all Hermitian positive semidefinite matrices $A,B \in \C^{d\times d}$, we have
\begin{equation} \label{eq:ns-matrices}
\mathrm{tr}\big( (A+B)^{q-1} A\big) \leq \min\left\{\frac{\mathrm{tr}(A^q)}{\lambda^r}  + \frac{\mathrm{tr}(B^{q-1}A)}{(1-\lambda)^r}: \ \lambda\in(0,1) \right\}.
\end{equation}
Note that \cite[Corollary~7.9]{NS16-Xp} is stated for real matrices but a direct inspection of the proof shows that the argument applies to Hermitian matrices as well, without the need for any modifications.


\subsection{Uniform smoothness and martingale type}

Let $p\in[1,2]$. Following Ball, Carlen and Lieb \cite{BCL94}, we say that a normed space $(X,\|\cdot\|_X)$ is \emph{$p$-uniformly smooth} if there exists a constant $S>0$ such that,
\begin{equation}
\forall \ x,y\in X,\qquad \frac{\|x\|_X^p+\|y\|_X^p}{2} \leq \Big\| \frac{x+y}{2}\Big\|_X^p + S^p  \Big\| \frac{x-y}{2}\Big\|_X^p.
\end{equation}
In \cite{Pis75}, Pisier discovered a deep link between uniform smoothness and vector-valued martingales. Recall that an $X$-valued \emph{martingale} adapted to a filtration $\{\mathscr{F}_i\}_{i=0}^n$ on a probability space $(E,\mathscr{F},\mu)$ is a sequence of measurable functions $\{\mathscr{M}_i: E \to X\}_{i=0}^n$ with the property that for each $i=0,1\ldots,n-1$,
\begin{equation}
\forall \ \omega\in E,\qquad \mathscr{M}_i(\omega) =\mb{E} \big[ \mathscr{M}_{i+1}\ | \ \mathscr{F}_i\big](\omega).
\end{equation}
Pisier proved in \cite{Pis75} that a normed space $X$ admits an equivalent $p$-uniformly smooth norm if and only if there exists a constant $C>0$ such that for every $n\in\N$, every $X$-valued martingale $\{\mathscr{M}_i\}_{i=0}^n$ satisfies
\begin{equation}
\mb{E} \big\| \mathscr{M}_n-\mathscr{M}_0\big\|_X^p \leq C^p \sum_{i=1}^n \mb{E} \big\| \mathscr{M}_i - \mathscr{M}_{i-1}\big\|_X^p.
\end{equation}
This inequality is the \emph{martingale type $p$} property of the space $X$.

The spaces  $L_p$ and $\msf{S}_p$ are 2-uniformly smooth for $p\geq2$ \cite{Han56,Lin63,TJ74}. Combining the quantitative estimates of \cite{BCL94} with \cite{Pis75}, we conclude that every $\msf{S}_p$-valued martingale  $\{\mathscr{M}_i\}_{i=0}^n$ satisfies
\begin{equation}
\mb{E} \big\| \mathscr{M}_n-\mathscr{M}_0\big\|_{\msf{S}_p}^2 \leq (p-1) \sum_{i=1}^n \mb{E} \big\| \mathscr{M}_i - \mathscr{M}_{i-1}\big\|_{\msf{S}_p}^2.
\end{equation}
More generally, the square function estimates in spaces of martingale type 2 \cite[Theorem~10.60]{Pis16} imply that for every $1\leq r<\infty$, every $\msf{S}_p$-valued  martingale  $\{\mathscr{M}_i\}_{i=0}^n$ satisfies
\begin{equation} \label{eq:square}
\mb{E} \big\| \mathscr{M}_n-\mathscr{M}_0\big\|_{\msf{S}_p}^r \lesssim_{p,r} \mb{E} \bigg( \sum_{i=1}^n \big\| \mathscr{M}_i - \mathscr{M}_{i-1}\big\|_{\msf{S}_p}^2 \bigg)^{\frac{r}{2}}.
\end{equation}


\subsection{Discrete Riesz transforms}

The proof of Theorem \ref{thm:rKS} crucially uses Lust-Piquard's discrete Riesz transform inequality \cite{LP98} (see also \cite{BELP08}). We first recall the following notation from analysis on the discrete hypercube. Given $N\in\N$ and a subset $A\subseteq [N]$, the Walsh function $w_A:\{-1,1\}^N\to\{-1,1\}$ is given by
\begin{equation}
\forall \ \e\in\{-1,1\}^N,\qquad w_A(\e) = \prod_{j\in A} \e_j.
\end{equation}
The Walsh functions form an orthonormal basis and thus any $h:\{-1,1\}^N \to \mathbb C$ can be expanded as
\begin{equation}
h = \sum_{A\subseteq [N]} \widehat{h}(A) w_A
\end{equation}
for some coefficients $\widehat{h}(A)\in \C$. Then, for any $j = 1, \dots, N$, the $j$-th partial derivative of $h$ is the function
\begin{equation}
\forall \e\in\{-1,1\}^N,\qquad \partial_j h(\varepsilon) \eqdef \frac{h(\varepsilon) - h(\varepsilon_1, \dots, - \varepsilon_j, \dots, \varepsilon_N)}{2}. 
\end{equation}
Moreover, given $\alpha>0$, the fractional Laplacian $\Delta^\alpha$ acts on a function $h$ by
\begin{equation}
\Delta^{\alpha} h = \sum_{A\subseteq[N]} |A|^\alpha \widehat{h}(A) w_A.
\end{equation}
Lust-Piquard's Riesz transform inequalities assert that for every $p\geq2$ and every $h:\{-1,1\}^N\to\C$,
\begin{equation} \label{eq:lp}
\frac{1}{p^{\frac32}} \big\| \Delta^{\frac12}h\big\|_{L_p}\lesssim \Bigg(\mb{E} \Big\| \sum_{j=1}^N \delta_j \partial_j h\Big\|_{L_p}^p \Bigg)^{\frac{1}{p}} \lesssim p \big\| \Delta^{\frac12}h\big\|_{L_p},
\end{equation}
where all $L_p$ norms are with respect to the uniform measure on the hypercube and the expectation is with respect to a uniform $\delta\in\{-1,1\}^N$. The fact that \eqref{eq:lp} can be extended to $\msf{S}_p$-valued functions was observed in \cite[Section~4]{Nao16} (see also the related works \cite{JMP18,CCP24,CCP25}).


\subsection{From metric to linear}

We prove the following simple implication.

\begin{proposition}
Let $(X,\|\cdot\|_X)$ be a normed space and $p\geq1$. If $X$ is reverse KS$_p$ metric space in the sense of \eqref{eq:rKS-def}, then it is a reverse KS$_p$ normed space in the sense of \eqref{eq:rKS-lin}.
\end{proposition}

\begin{proof}
Fix $s,n\in\N$ and let $z_{jk}\in X$, where $j=1,\ldots,s$ and $k=1,\ldots,n$. Let $m$ be as given in Definition \ref{def:rKS}. Consider the function $f:\Z_{2m}^{s\times n}\to X$ given by
\begin{equation}
\forall \ x\in\Z_{2m}^{s\times n},\qquad f(x) = \sum_{j=1}^s \sum_{k=1}^n e^{\frac{\pi i x_{jk}}{m}} z_{jk},
\end{equation}
which is clearly $2m$-periodic in each variable and thus well defined. Then
\begin{equation}
\mb{E} \bigg\| f\Big(x+m \sum_{j=1}^s e_{j k_j}\Big) - f(x) \bigg\|_{X}^p = 2^p \mb{E}\bigg\|  \sum_{j=1}^s  e^{\frac{\pi i x_{jk_j}}{m}} z_{j k_j} \bigg\|_{X}^p \geq 2^p \mb{E}\bigg\|  \sum_{j=1}^s  \cos\Big(\tfrac{\pi x_{jk_j}}{m}\Big) z_{j k_j} \bigg\|_{X}^p.
\end{equation}
The last inequality follows by writing $\cos\theta=\frac{e^{i\theta}+e^{-i\theta}}{2}$ and using that $x$ is a symmetric random vector independent of the mapping ${\bf k}:[s]\to[n]$. Moreover,
\begin{equation}
\begin{split}
2^p \mb{E}\bigg\|  & \sum_{j=1}^s  \cos\Big(\tfrac{\pi x_{jk_j}}{m}\Big) z_{j k_j} \bigg\|_{X}^p = 2^p \mb{E}\bigg\|  \sum_{j=1}^s \e_j \Big| \cos\Big(\tfrac{\pi x_{jk_j}}{m}\Big)\Big| z_{j k_j} \bigg\|_{X}^p  \geq 2^p\mb{E} \bigg\|  \sum_{j=1}^s \e_j \mb{E}\Big| \cos\Big(\tfrac{\pi x_{11}}{m}\Big)\Big| z_{j k_j} \bigg\|_{X}^p,
\end{split}
\end{equation}
by the symmetry of the random variable $\cos(\tfrac{\pi x_{11}}{m})$ and Jensen's inequality. Now,
\begin{equation}
\mb{E}\Big| \cos\Big(\tfrac{\pi x_{11}}{m}\Big)\Big| = \frac{1}{m} \sum_{\ell=0}^{m-1} \Big| \cos\Big(\tfrac{\pi \ell}{m}\Big) \Big| = 
\left\{
  \begin{array}{ll}
    \displaystyle \frac{1}{m\sin\left(\frac{\pi}{2m}\right)},
      & m \text{ odd}, \\[6pt]
    \displaystyle \frac{1}{m\tan\left(\frac{\pi}{2m}\right)},
      & m \text{ even}
  \end{array}\right\} \geq \frac12.
\end{equation}
Combining the above, we conclude that
\begin{equation} \label{eq:lin-lb}
\mb{E} \bigg\| f\Big(x+m \sum_{j=1}^s e_{j k_j}\Big) - f(x) \bigg\|_{X}^p \geq \mb{E} \bigg\|  \sum_{j=1}^s \e_j z_{j k_j} \bigg\|_{X}^p.
\end{equation}
On the other hand, for a fixed $j=1,\ldots,s$,
\begin{equation}
\mb{E} \bigg\| f\Big(x+\sum_{k=1}^n y_k e_{jk}\Big)-f(x)\bigg\|_{X}^p = \mb{E}\bigg\| \sum_{k=1}^n \big(e^{\frac{\pi i y_k}{m}}-1\big) e^{\frac{\pi i x_{jk}}{m}} z_{jk}\bigg\|_X^p = \mb{E}\bigg\| \sum_{k=1}^n \delta_k \big(e^{\frac{\pi i y_k}{m}}-1\big) e^{\frac{\pi i x_{jk}}{m}} z_{jk}\bigg\|_X^p,
\end{equation}
where the last step uses the symmetry of the complex random variable $e^{\frac{\pi i  x}{m}}$. Therefore, by Kahane's contraction principle for complex variables \cite[Section~12.1]{Gar07},  we get
\begin{equation} \label{eq:lin-ub}
\begin{split}
 \mb{E}\bigg\| \sum_{k=1}^n \delta_k \big(e^{\frac{\pi i y_k}{m}}-1\big) &e^{\frac{\pi i x_{jk}}{m}} z_{jk}\bigg\|_X^p
 \\ & \leq 2^p\max_{y\in\{-1,1\}, x\in\Z_{2m}} \Big| \big(e^{\frac{\pi i y}{m}}-1\big) e^{\frac{\pi i x}{m}} \Big|^p \  \mb{E} \bigg\| \sum_{k=1}^n \delta_k z_{jk}\bigg\|_X^p \leq \Big(\frac{2\pi}{m}\Big)^p \  \mb{E} \bigg\| \sum_{k=1}^n \delta_k z_{jk}\bigg\|_X^p.
 \end{split}
\end{equation}
Combining the metric inequality \eqref{eq:rKS-def} with \eqref{eq:lin-lb} and \eqref{eq:lin-ub}, we conclude that
\begin{equation}
 \mb{E} \bigg\|  \sum_{j=1}^s \e_j z_{j k_j} \bigg\|_{X}^p \leq (2\pi\Gamma)^p \Big( \frac1n + \frac{s^{\frac{p}{2}-1}}{n^{\frac{p}{2}}} \Big)\sum_{j=1}^s \mb{E} \bigg\| \sum_{k=1}^n \delta_k z_{jk}\bigg\|_X^p,
\end{equation}
which is the desired linear inequality.
\end{proof}


\section{The linear reverse KS inequality in $\msf{S}_p$} \label{sec:3}

The main result of this section is the noncommutative analogue of Proposition \ref{prop:use-Ros}.

\begin{theorem} \label{thm:linear}
For $p\geq2$, $\msf{S}_p$ is a reverse KS$_p$ normed space in the sense of \eqref{eq:rKS-lin}.
\end{theorem}

As every finite-dimensional subspace of $\msf{S}_p$ embeds almost isometrically into $\msf{S}_p^d = (\C^{d\times d},\|\cdot\|_{\msf{S}_p})$ for some $d$, it suffices to consider matrices $A_{jk}\in \msf{S}_p^d$, where $j=1,\ldots,s$ and $k=1,\ldots,n$. We will prove that
\begin{equation}
\mathbb E \bigg\|\sum_{j=1}^s \varepsilon_j A_{jk_j}\bigg\|_{\msf{S}_p}^p \lesssim_p \Big(\frac{1}{n} + \frac{s^{\frac{p}{2}-1}}{n^{\frac{p}{2}}}\Big) \sum_{j=1}^{s} \mathbb E \bigg\|\sum_{k=1}^n \delta_k A_{jk}\bigg\|_{\msf{S}_p}^p.
 \end{equation}
 By the noncommutative Khintchine inequality \eqref{eq:ncK}, this is equivalent to
 \begin{equation} \label{eq:lin-goal}
\mb{E} \Bigg[ \mathrm{tr}\Big( \sum_{j=1}^s A_{jk_j}^\ast A_{jk_j} \Big)^{\frac{p}{2}} + \mathrm{tr}\Big( \sum_{j=1}^s A_{jk_j} A_{jk_j}^\ast \Big)^{\frac{p}{2}} \Bigg]  \lesssim_p  \Big(\frac{1}{n} + \frac{s^{\frac{p}{2}-1}}{n^{\frac{p}{2}}}\Big) \sum_{j=1}^{s} \Bigg\{\mathrm{tr}\Big( \sum_{k=1}^n A_{jk}^\ast A_{jk} \Big)^{\frac{p}{2}} + \mathrm{tr}\Big( \sum_{k=1}^n A_{jk} A_{jk}^\ast \Big)^{\frac{p}{2}}\Bigg\}
\end{equation}
The proof relies on the following proposition, which follows closely the proof of \cite[Lemma~7.4]{NS16-Xp}.

\begin{proposition} \label{prop:schatten}
Let $q \in [1,\infty)$ and $s,n,d \in \mathbb N$. For any positive semidefinite matrices $B_{jk} \in \C^{d\times d}$, where $j=1,\ldots,s$ and $k=1,\ldots,n$, we have
  \begin{equation} \label{eq:lin-prop}
  \mathbb E\, \Tr {\bigg(\sum_{j=1}^s B_{jk_j}\bigg)}^q \lesssim_q \frac{1}{n} \sum_{j=1}^s \sum_{k=1}^n \Tr \big(B_{jk}^q\big) + \frac{s^{q-1}}{n^q} \sum_{j=1}^s  \Tr \bigg(\sum_{k=1}^n B_{jk}\bigg)^q.
 \end{equation} 
\end{proposition}

\begin{proof}
  First fix a mapping $\mathbf{k} : [s] \to [n]$ and $i \in [s]$. By \eqref{eq:ns-matrices}, for $r = \max \{q-2,0\}$ and any $\lambda\in(0,1)$,
  \begin{equation}
  \Tr \Bigg({\bigg(\sum_{j=1}^s B_{jk_j}\!\bigg)\!}^{q-1} \! \! B_{ik_i}\Bigg) \leq \frac{1}{\lambda^r} \Tr \big(B_{ik_i}^q\big) + \frac{1}{(1 - \lambda)^r}  \Tr \Bigg({\bigg(\sum_{\substack{j=1 \\ j \neq i}}^s B_{jk_j}\!\bigg)\!}^{q-1} \! \! B_{ik_i}\Bigg).
  \end{equation}
  Notice that by the linearity of the trace,
  \begin{equation}
 \sum_{i=1}^{s} \Tr \Bigg({\bigg(\sum_{j=1}^s B_{jk_j}\!\bigg)\!}^{q-1} \! \! B_{ik_i}\Bigg) = \Tr {\bigg(\sum_{j=1}^s B_{jk_j}\bigg)\!}^q.
  \end{equation}
  Therefore, summing up both sides of the inequality over $i \in [s]$ and averaging over all $\mathbf{k}$, we obtain
  \begin{align} \label{eq:lambda_inequality}
  \mathbb E\,\Tr {\bigg(\sum_{j=1}^s B_{jk_j}\bigg)\!}^q &\leq \frac{1}{\lambda^r} \sum_{i=1}^s  \mathbb E \! \big[\Tr \big(B_{ik_i}^q\big)\big] + 
  \frac{1}{(1 - \lambda)^r} \sum_{i=1}^{s} \mathbb E \! \Bigg[ \Tr \Bigg({\bigg(\sum_{\substack{j=1 \\ j \neq i}}^s B_{jk_j}\!\bigg)\!}^{q-1} \! \! B_{ik_i}\Bigg)\Bigg].
  \end{align}
  For the first expectation, we have that 
  \begin{equation}
    \sum_{i=1}^s  \mathbb E \! \big[\Tr \big(B_{ik_i}^q\big)\big]  = \frac{1}{n} \sum_{j=1}^s \sum_{k=1}^n \Tr \! \big(B_{jk}^q\big) \eqdef V. \label{eq:V_term}
  \end{equation}
  For the second term, we use that $k_i$ is independent of $k_j$ for $i \neq j$ and H\"older's inequality for trace norms to obtain
  \begin{equation}
  \begin{split}
  \sum_{i=1}^{s} \mathbb E& \! \Bigg[ \Tr \Bigg({\bigg(\sum_{\substack{j=1 \\ j \neq i}}^s B_{jk_j}\!\bigg)\!}^{q-1} \! \! B_{ik_i}\Bigg)\Bigg]  = \sum_{i=1}^{s} \mathbb E \! \Bigg[ \Tr \Bigg({\bigg(\sum_{\substack{j=1 \\ j \neq i}}^s B_{jk_j}\!\bigg)\!}^{q-1} \! \! \bigg(\frac{1}{n} \sum_{k=1}^n B_{ik} \bigg)\Bigg)\Bigg]
  \\ &\leq \sum_{i=1}^{s} \mathbb E  \! \Bigg[\Bigg(\Tr {\bigg(\sum_{\substack{j=1 \\ j \neq i}}^s B_{jk_j}\!\bigg)\!}^{q}\Bigg)^{1 - \frac{1}{q}} \Bigg] \Bigg(\Tr \bigg( \frac{1}{n} \sum_{k=1}^nB_{ik} \bigg)^q \Bigg)^\frac{1}{q} \leq \mathbb E  \! \Bigg[\Bigg(\Tr {\bigg(\sum_{j=1}^s B_{jk_j}\!\bigg)\!}^{q}\Bigg)^{1 - \frac{1}{q}} \Bigg]  \sum_{i=1}^s \Bigg(\Tr \bigg( \frac{1}{n} \sum_{k=1}^nB_{ik} \bigg)^q \Bigg)^\frac{1}{q} , 
  \end{split}
  \end{equation}
where in the last inequality we used the trivial positive semidefinite inequality 
\begin{equation}
\sum_{\substack{j=1 \\ j \neq i}}^s B_{jk_j} \preceq \sum_{j=1}^s B_{j k_j}.
\end{equation}
By a further application of Jensen's inequality for the concave function $x\mapsto x^{1-\frac1q}$, we finally get
\begin{equation} \label{eq:U_and_W_term}
 \sum_{i=1}^{s} \mathbb E \! \Bigg[ \Tr \Bigg({\bigg(\sum_{\substack{j=1 \\ j \neq i}}^s B_{jk_j}\!\bigg)\!}^{q-1} \! \! B_{ik_i}\Bigg)\Bigg] \leq   \mathbb E  \! \Bigg[\Tr {\bigg(\sum_{j=1}^s B_{jk_j}\!\bigg)\!}^{q} \Bigg]^{1 - \frac{1}{q}}  \sum_{i=1}^s \Bigg(\Tr \bigg( \frac{1}{n} \sum_{k=1}^nB_{ik} \bigg)^q \Bigg)^\frac{1}{q}.
\end{equation}
Let us denote 
  \begin{equation}
  U \eqdef  \mathbb E\,\Tr {\bigg(\sum_{j=1}^s B_{jk_j}\bigg)\!}^q  \qquad \mbox{and} \qquad W^{\frac1q} \eqdef \sum_{i=1}^s \Bigg(\Tr \bigg( \frac{1}{n} \sum_{k=1}^nB_{ik} \bigg)^q \Bigg)^\frac{1}{q}.
  \end{equation}
  In this notation, plugging \eqref{eq:V_term} and \eqref{eq:U_and_W_term} into \eqref{eq:lambda_inequality} yields
  \begin{equation}
  U \leq \frac{1}{\lambda^r} V + \frac{1}{(1 - \lambda)^r}  W^{\frac{1}{q}} U^{1 - \frac{1}{q}}.
  \end{equation}
Choosing the parameter 
\begin{equation}
\lambda = \frac{V^{\frac{1}{r+1}}}{V^{\frac{1}{r+1}} + W^{\frac{1}{q(r+1)}} U^{\frac{q-1}{q(r+1)}}} \in (0,1)
\end{equation}
yields
 \begin{equation}
  U^{\frac{1}{r+1}} \leq  V^{\frac{1}{r+1}} + W^{\frac{1}{q(r+1)}} U^{\frac{q-1}{q(r+1)}} \leq V^{\frac{1}{r+1}} + \frac{1}{q} W^{\frac{1}{r+1}} + \frac{q-1}{q} U^{\frac{1}{r+1}}.
  \end{equation}
  This implies the cleaner bound
  \begin{equation}
  U \leq \big( qV^{\frac{1}{r+1}} + W^{\frac{1}{r+1}} \big)^{r+1} \leq \big( q^{\frac{r+1}{r}}+1\big)^{r} (V+W),
  \end{equation}
  that is
  \begin{equation}
\mathbb E\,\Tr {\bigg(\sum_{j=1}^s B_{jk_j}\bigg)\!}^q \lesssim_q \frac{1}{n} \sum_{j=1}^s \sum_{k=1}^n \Tr \! \big(B_{jk}^q\big) + \Bigg( \sum_{j=1}^s \Bigg(\Tr \bigg( \frac{1}{n} \sum_{k=1}^nB_{jk} \bigg)^q \Bigg)^\frac{1}{q} \Bigg)^q.
  \end{equation}
  Finally, since $q \geq 1$, we have $(\beta_1+\cdots+\beta_s)^q \leq s^{q-1} (\beta_1^q+\cdots+\beta_s^q)$ for $\beta_i>0$, thus
  \begin{equation}
  \Bigg( \sum_{j=1}^s \Bigg(\Tr \bigg( \frac{1}{n} \sum_{k=1}^nB_{jk} \bigg)^q \Bigg)^\frac{1}{q} \Bigg)^q \leq \frac{s^{q-1}}{n^q}   \sum_{j=1}^s \Tr \bigg(\sum_{k=1}^nB_{jk} \bigg)^q  
  \end{equation}
and this concludes the proof.
\end{proof}

Theorem \ref{thm:linear} now follows from Proposition \ref{prop:schatten}.

\begin{proof} [Proof of Theorem \ref{thm:linear}]
To prove \eqref{eq:lin-goal}, apply \eqref{eq:lin-prop} with $q=\frac{p}{2}\geq1$ to the matrices $B_{jk} = A_{jk}^\ast A_{jk}$ and $B_{jk} = A_{jk} A_{jk}^\ast$ and add up the corresponding inequalities.
\end{proof}


\section{Proof of Theorem \ref{thm:rKS}} \label{sec:4}


\subsection{Setup}

Given a subset $\Omega \subseteq [s] \times [n]$, we denote its complement in $[s] \times [n]$ as $\Omega^c$. Furthermore, for any $\varepsilon \in \{-1,1\}^{s \times n}$, let 
\begin{equation} \label{eq:e-eps}
\varepsilon_\Omega \eqdef \sum_{(j,k) \in \Omega} \varepsilon_{jk}e_{jk} \qquad \mbox{and} \qquad e_\Omega \eqdef \sum_{(j,k)\in\Omega} e_{jk}.
\end{equation}
Given $f:\mathbb Z_{8m} \to X$ and $\Omega \subseteq [s] \times [n]$, define the action of the smoothing operator $\mathsf{S}_\Omega $ on $f$ by
\begin{equation}
\forall \ x\in\Z_{8m}^{s\times n},\qquad \mathsf{S}_\Omega f(x) \eqdef \mathbb E \big[f(x + 2\delta_{\Omega^c})\big],
\end{equation}
where $\delta\in\{-1,1\}^{s\times n}$ is chosen uniformly at random.  Similarly, for a function  $g: \{-1,1\}^{s \times n} \to X$ and a subset $\Omega\subseteq [s]\times[n]$, the action of the averaging operator $\mathsf{A}_{\Omega}$ on $g$ is given by
\begin{equation}
\forall \ \e\in\{-1,1\}^{s\times n}, \qquad \mathsf{A}_{\Omega} g(\varepsilon) \eqdef \mb{E} \big[ g(\varepsilon_\Omega+\delta_{\Omega^c}) \big],
\end{equation}
where again $\delta\in\{-1,1\}^{s\times n}$ is chosen uniformly at random. 

Given a function $f:\Z_{8m}^{s\times n}\to X$ and a point $x \in \mathbb Z_{8m}$, we shall consider the function $f_x:\{-1,1\}^{s\times n}\to X$ defined by $f_x(\varepsilon) = f(x + 2 \varepsilon)$, where $\e\in\{-1,1\}^{s\times n}$. The action of $\msf{A}_\Omega$ on $f_x$ then can be expressed as
\begin{equation}   \label{eq:averaging_operators}
\forall \ \e\in\{-1,1\}^{s\times n},\qquad \mathsf A_\Omega f_x(\varepsilon) = \mb{E} \big[ f_x(\e_\Omega+\delta_{\Omega^c})\big] = \mb{E} \big[ f(x+2\e_\Omega+2\delta_{\Omega^c})\big] = S_\Omega f (x + 2 \varepsilon_\Omega).
\end{equation}

Finally, for a mapping ${\bf k}: [s] \to [n]$, we will denote its graph as
\begin{equation}
\grk \eqdef \big\{(j,k_j): j = 1, \dots, s\big\} \subseteq [s] \times [n],
\end{equation}
where $k_j = {\bf k}(j)$ and by $\grk^c$ the complement of $\grk$ in $[s] \times [n]$. 

The outline of the smoothing and approximation argument leading to the proof of Theorem \ref{thm:rKS} is the following: we shall express the target inequality \eqref{eq:rKS} in terms of the functions $f_x$ on the hypercube, approximate each of them by their averaged versions $\mathsf{A}_{\grk}f_x$, control the error of approximation using uniform smoothness and prove the inequality for these operators using discrete Riesz transforms.


\subsection{Approximation} \label{subsec:martingale}
We start by controlling the distance between $f_x$ and $\mathsf{A}_{\grk} f_x$.

\begin{lemma} \label{lem:approx-1}
Fix $p \geq 2$ and $s,n,m\in\N$. Let $\mathbf{k}:[s] \to [n]$ be  a  mapping. Then, every $f:\Z_{8m}^{s\times n}\to \msf{S}_p$ satisfies 
\begin{equation} \label{eq:approx-1}
\forall \ x\in\Z_{8m}^{s\times n},\qquad \mathbb E \!\left\|\mathsf{A}_{\grk}f_x(\varepsilon) - f_x(\varepsilon)\right\|_{\msf{S}_p}^p \lesssim_p  s^{\frac{p}{2} - 1} \sum_{j=1}^s  \mathbb E \!\Big\|f_x(\e) - \msf{A}_{\msf{V}_j^c}f_x(\e) \Big\|_{\msf{S}_p}^p,
\end{equation}
where $\msf{V}_j$ is the set of coordinates $\{(j,k): \ k\neq k_j\} \subseteq [s]\times[n]$.
\end{lemma}

\begin{proof}
Let $\{\mathcal{F}_j\}_{j=0}^s$ be the filtration on subsets of $\{-1,1\}^{s\times n}$ given by
\begin{equation}
\mathcal{F}_0 = \sigma\big( \{\e_{1k_1},\ldots,\e_{s k_s}\}\big) \qquad \mbox{and} \qquad \mathcal{F}_j = \mathcal{F}_{j-1} \vee \sigma \!\big(\{\varepsilon_{jk} : \ k = 1, \dots, n\}\big).
\end{equation}
Consider the martingale $\{\mathscr{M}_j = \mathbb E [f_x \mid \!\mathcal{F}_j]\}_{j=0}^s$ and notice that $\mathscr{M}_s \equiv f_x$ and $\mathscr{M}_0 = \mathsf{A}_{\grk}f_x$.  Since $\msf{S}_p$ has martingale type 2, by the square function estimate \eqref{eq:square} with $r=p$,  we have
\begin{equation}
\mathbb E \!\left\|\mathsf{A}_{\grk}f_x(\varepsilon) - f_x(\varepsilon)\right\|_{\msf{S}_p}^p = \mb{E} \big\| \mathscr{M}_s-\mathscr{M}_0\big\|_{\msf{S}_p}^p \lesssim_{p} \mb{E} \bigg( \sum_{j=1}^s \big\| \mathscr{M}_j - \mathscr{M}_{j-1}\big\|_{\msf{S}_p}^2 \bigg)^{\frac{p}{2}}\leq s^{\frac{p}{2}-1} \sum_{j=1}^s \mb{E} \big\| \mathscr{M}_j - \mathscr{M}_{j-1}\big\|_{\msf{S}_p}^p.
\end{equation}
Observe that, by the defining property of conditional expectations, for $j=1,\ldots,n$,
\begin{equation}
\mathscr{M}_{j-1} = \mb{E} \big[ \mathscr{M}_j \mid \mathscr{F}_{j-1}\big] =   \msf{A}_{\msf{V}_j^c}\mathscr{M}_j =  \mb{E} \big[  \msf{A}_{\msf{V}_j^c} f_x \mid \mathscr{F}_{j}\big],
\end{equation}
where $\msf{V}_j = \{(j,k): \ k\neq k_j\} \subseteq [s]\times[n]$. Thus, by Jensen's inequality, we conclude that
\begin{equation}
\mathbb E \!\big\|\mathscr{M}_j- \mathscr{M}_{j-1}\big\|_{\msf{S}_p}^p = \mb{E} \Big\| \mb{E}\big[ f_x - \msf{A}_{\msf{V}_j^c} f_x \mid \mathscr{F}_{j} \big] \Big\|_{\msf{S}_p}^p \leq \mathbb E \!\Big\|f_x(\e) - \msf{A}_{\msf{V}_j^c}f_x(\e) \Big\|_{\msf{S}_p}^p. \hfill\qedhere
\end{equation}
\end{proof}

Taking a further average over $x\in\Z_{8m}^{s\times n}$ implies the following explicit approximation error.

\begin{lemma} \label{lem:mgale_approx}
Fix $p \geq 2$,  $s,n,m\in\N$ and a mapping $\mathbf{k}:[s] \to [n]$. Then, every $f:\Z_{8m}^{s\times n}\to \msf{S}_p$ satisfies 
\begin{equation}
\mathbb E \!\left\|\mathsf{A}_{\grk}f_x(\varepsilon) - f_x(\varepsilon)\right\|_{\msf{S}_p}^p \lesssim_p  s^{\frac{p}{2} - 1} \sum_{j=1}^s  \mathbb E \!\Big\|f\Big(x + \sum_{k=1}^{n}\delta_{k}e_{jk}\Big)-f(x)  \Big\|_{\msf{S}_p}^p.
\end{equation}
\end{lemma}

\begin{proof}
Using Lemma \ref{lem:approx-1} and translation invariance on the finite group $\Z_{8m}^{s\times n}$, we have
\begin{equation} \label{eq:74}
\begin{split} 
\mathbb E \!\Big\|\mathsf{A}_{\grk}f_x(\varepsilon) &- f_x(\varepsilon)\Big\|_{\msf{S}_p}^p  \lesssim_p  s^{\frac{p}{2} - 1} \sum_{j=1}^s  \mathbb E \!\Big\|f_x(\e) - \msf{A}_{\msf{V}_j^c}f_x(\e) \Big\|_{\msf{S}_p}^p \\ & \stackrel{\eqref{eq:averaging_operators}}{=} s^{\frac{p}{2} - 1} \sum_{j=1}^s  \mathbb E \!\Big\|f(x+2\e) - \msf{S}_{\msf{V}_j^c}f(x+2\e_{\msf{V}_j^c}) \Big\|_{\msf{S}_p}^p = s^{\frac{p}{2} - 1} \sum_{j=1}^s  \mathbb E \!\Big\|f(x) - \msf{S}_{\msf{V}_j^c}f(x-2\e_{\msf{V}_j}) \Big\|_{\msf{S}_p}^p.
\end{split}
\end{equation}
Now, for a fixed $x\in\Z_{8m}^{s\times n}$, $\e\in\{-1,1\}^{s\times n}$ and $j=1,\ldots,s$,
\begin{equation*}
\begin{split}
\Big\|f(x) - & \msf{S}_{\msf{V}_j^c}  f(x-2\e_{\msf{V}_j}) \Big\|_{\msf{S}_p}^p \leq\mb{E} \big\|f(x) - f\big(x+2\delta_{\msf{V}_j} - 2\e_{\msf{V}_j}\big) \big\|_{\msf{S}_p}^p
\\ & \leq 2^{p-1} \mb{E}\Big[ \Big\|f(x) - f\Big(x+ \sum_{k=1}^n (\delta_{jk} - \e_{jk}) e_{jk}\Big) \Big\|_{\msf{S}_p}^p + \Big\| f\Big(x+ \sum_{k=1}^n (\delta_{jk} - \e_{jk}) e_{jk}\Big)- f\big(x+2\delta_{\msf{V}_j} - 2\e_{\msf{V}_j}\big) \Big\|_{\msf{S}_p}^p \Big],
\end{split}
\end{equation*}
where the expectations are with respect to $\delta\in\{-1,1\}^{s\times n}$. Averaging with respect to the uniform measure on $(x,\e)\in\Z_{8m}^{s\times n} \times \{-1,1\}^{s\times n}$, using translation invariance and reindexing $\delta_k\equiv\delta_{jk}$, $\e_k \equiv \e_{jk}$, we thus get
\begin{equation} \label{eq:75}
\mb{E} \Big\|f(x) -  \msf{S}_{\msf{V}_j^c} f(x-2\e_{\msf{V}_j}) \Big\|_{\msf{S}_p}^p \leq 2^p \mb{E} \Big\|f(x) - f\Big(x+ \sum_{k=1}^n (\delta_{k} - \e_{k}) e_{jk}\Big) \Big\|_{\msf{S}_p}^p.
\end{equation}
By a further application of the triangle inequality, translation invariance and symmetry,
\begin{equation} \label{eq:76}
\begin{split}
\mb{E} \Big\|f(x) - & f\Big(x+ \sum_{k=1}^n (\delta_{k} - \e_{k}) e_{jk}\Big) \Big\|_{\msf{S}_p}^p
\\ & \leq 2^{p-1} \mb{E}\Big[ \Big\|f(x) - f\Big(x+ \sum_{k=1}^n \delta_{k} e_{jk}\Big) \Big\|_{\msf{S}_p}^p + \Big\|f\Big(x+ \sum_{k=1}^n \delta_{k} e_{jk}\Big) - f\Big(x+ \sum_{k=1}^n (\delta_{k} - \e_{k}) e_{jk}\Big) \Big\|_{\msf{S}_p}^p \Big]
\\ & = 2^p \mb{E}\Big\|f\Big(x+ \sum_{k=1}^n \delta_{k} e_{jk}\Big) - f(x) \Big\|_{\msf{S}_p}^p.
\end{split}
\end{equation}
Plugging \eqref{eq:75} and \eqref{eq:76} into \eqref{eq:74} concludes the proof.
\end{proof}


\subsection{Smoothing}

Given a subset  $\Omega \subseteq [s]\times[n]$,  a parameter $\alpha \in \mathbb R\setminus\{0\}$ and a function $h:\{-1,1\}^{s\times n}\to X$, the function $\Delta_\Omega^\alpha h : \{-1,1\}^{s\times n} \to X$ is given by 
\begin{equation}
\forall \ \e\in\{-1,1\}^{s\times n},\qquad \Delta_\Omega^\alpha h (\varepsilon) \eqdef \sum_{\substack{A \subseteq [s]\times[n], \\ A \cap \Omega \neq \emptyset }} |A \cap S|^\alpha \widehat h (A) W_A(\varepsilon).
\end{equation}
An application of Lust-Piquard's Riesz transform inequality \eqref{eq:lp} on the coordinates in $\Omega\neq\emptyset$ (see, e.g. \cite[equation (32)]{Nao16}) shows that for any $p\geq2$, every $h:\{-1,1\}^{s\times n}\to\msf{S}_p$ satisfies
\begin{equation}\label{eq:lust_piquard_riesz}
\frac{1}{p^{\frac32}} \big\| \Delta_\Omega^{\frac12}h\big\|_{L_p(\msf{S}_p)}\lesssim \Bigg(\mb{E} \Big\| \sum_{(j,k)\in\Omega} \delta_{jk} \partial_{jk} h\Big\|_{L_p(\msf{S}_p)}^p \Bigg)^{\frac{1}{p}} \lesssim p \big\| \Delta_\Omega^{\frac12}h\big\|_{L_p(\msf{S}_p)},
\end{equation}

The main result of this section is the following control of differences of averages of $f_x$ under $\msf{A}_{\grk}$.

\begin{lemma}\label{lem:smoothing}
  Fix $p\geq2$ and $s,n\in\N$. Then, every $f:\Z_{8m}^{s\times n}\to\msf{S}_p$ satisfies,
\begin{equation}
   \mathbb E \Big\|\mathsf{A}_{\grk} f_{x}(\varepsilon) - \mathsf{A}_{\grk}f_x(-\varepsilon) \Big\|_{\msf{S}_p}^p \lesssim_p \Big(\frac{1}{n} + \frac{s^{\frac{p}{2}-1}}{n^{\frac{p}{2}}}\Big)\sum_{j=1}^s \mathbb E \!\Big\|f\!\Big(x + \sum_{k=1}^{n}\delta_{k}e_{jk}\Big) - f(x)  \Big\|_{\msf{S}_p}^p.
\end{equation}
\end{lemma}

\begin{proof}
Consider the function $h_x:\{-1,1\}^{s\times n}\to \msf{S}_p$ given by 
\begin{equation}
\forall \ \e\in\{-1,1\}^{s\times n}, \qquad h_x(\varepsilon) \eqdef f_x(\e) - f_x(-\e) = f(x+2\varepsilon) - f(x-2\varepsilon).
\end{equation}
We use the following crucial observation of Naor from \cite[Lemma~12]{Nao16}:
\begin{equation}
\msf{A}_{\grk} = \msf{A}_{\grk} \Delta_{\grk}^{\frac12} \Delta_{[s]\times[n]}^{-\frac12}.
\end{equation}
To see this, observe that for a subset $A\subseteq [s]\times[n]$, the action of both sides on the Walsh function $w_A$ is
\begin{equation*}
\msf{A}_{\grk} \Delta_{\grk}^{\frac12} \Delta_{[s]\times[n]}^{-\frac12} w_A= \frac{|A\cap\grk|^{\frac12}}{|A|^{\frac12}} \msf{A}_{\grk} w_A = \frac{|A\cap\grk|^{\frac12}}{|A|^{\frac12}} {\bf 1}_{\{A \subseteq \grk\}} w_A = {\bf 1}_{\{A \subseteq \grk\}} w_A = \msf{A}_{\grk} w_A.
\end{equation*}
Hence, for a fixed $x\in\mb{Z}_{8m}^{s\times n}$ and mapping ${\bf k}:[s]\to[n]$, by linearity and Jensen's inequality, we have
\begin{equation}
 \mathbb E \Big\|\mathsf{A}_{\grk} f_{x}(\varepsilon) - \mathsf{A}_{\grk}f_x(-\varepsilon) \Big\|_{\msf{S}_p}^p = \mb{E} \big\|\mathsf{A}_\grk h_x(\e) \big\|_{\msf{S}_p}^p \leq \Big\|\Delta_{\grk}^\frac{1}{2} \Delta_{[s]\times [n]}^{-\frac{1}{2}} h_x\Big\|_{L_p(\msf{S}_p)}^p. 
\end{equation}
By Lust-Piquard's discrete Riesz transform inequality \eqref{eq:lust_piquard_riesz}, we have that 
\begin{equation}
\Big\|\Delta_{\grk}^\frac{1}{2} \Delta_{[s]\times [n]}^{-\frac{1}{2}} h_x\Big\|^p_{L_p(\msf{S}_p)} \lesssim_p \mathbb E \Big\|\sum_{j=1}^s \delta_j \partial_{jk_j} \Delta_{[s]\times [n]}^{-\frac{1}{2}} h_x\Big\|_{L_p(\msf{S}_p)}^p.
\end{equation}
Now we apply Theorem \ref{thm:linear} conditionally on $\e$, which yields that when we further average over $\mathbf{k}:[s]\to[n]$,
\begin{equation} \label{eq:riesz_transform_linear_applied}
  \mathbb E \Big\|\sum_{j=1}^s \delta_j \partial_{jk_j} \Delta_{[s]\times [n]}^{-\frac{1}{2}} h_x(\varepsilon)\Big\|_{\msf{S}_p}^p \lesssim_p \Big(\frac{1}{n} + \frac{s^{\frac{p}{2}-1}}{n^{\frac{p}{2}}}\Big) \sum_{j=1}^s \mathbb E \! \Big\|\sum_{k=1}^n \delta_k \partial_{jk} \Delta_{[s]\times [n]}^{-\frac{1}{2}} h_x(\varepsilon)\Big\|_{\msf{S}_p}^p.
\end{equation}
Fix any $j \in [s]$ and consider the $j$-th row $\msf{R}_j = \{j\}\times[n] \subseteq [s]\times [n]$. Let $H_j:\{-1,1\}^{s\times n}\to\msf{S}_p$ be
\begin{equation} \label{eq:averaged_h}
\forall \ \e\in\{-1,1\}^{s\times n},\qquad H_j(\varepsilon) \eqdef \mathsf A_{\msf{R}_j^c}\Delta_{[s]\times [n]}^{-\frac{1}{2}} h_x,
\end{equation}
the function obtained by averaging the values of $\Delta_{[s]\times [n]}^{-\frac{1}{2}} h_x$ over the random signs in the $j$-th row $\msf{R}_j$. Clearly, $H_j$ does not depend on any variable indexed by $\msf{R}_j$ and thus $\partial_{jk}H_j = 0$ for every $k$. Therefore,

\begin{equation}
\mathbb E \! \Big\|\sum_{k=1}^n \delta_k \partial_{jk} \Delta_{[s]\times [n]}^{-\frac{1}{2}} h_x(\varepsilon)\Big\|_{\msf{S}_p}^p = \mathbb E \! \Big\|\sum_{k=1}^n \delta_k \partial_{jk} \Big(  \Delta_{[s]\times [n]}^{-\frac{1}{2}}h_x(\varepsilon)-H_j(\e)\Big)\Big\|_{\msf{S}_p}^p.
\end{equation}
Since $j$ is fixed, we can reindex $\delta_k$ as $\delta_{jk}$ in the above Rademacher sum. Then, by Jensen's inequality applied conditionally on $\varepsilon$ and noting that Rademacher sums have mean zero, we get
\begin{equation}
\begin{split}
  \mathbb E \! \Big\|\sum_{k=1}^n \delta_k \partial_{jk} \Delta_{[s]\times [n]}^{-\frac{1}{2}} \Big(h_x(\varepsilon)-H_j(\e)\Big)\Big\|_{\msf{S}_p}^p & = \mathbb E \! \Big\|\sum_{k=1}^n \delta_{jk} \partial_{jk}  \Big(  \Delta_{[s]\times [n]}^{-\frac{1}{2}} h_x(\varepsilon)-H_j(\e)\Big)\Big\|_{\msf{S}_p}^p \\
  & \leq \mathbb E \! \Big\|\sum_{(i,k)\in[s]\times[n]} \delta_{ik} \partial_{ik} \Big( \Delta_{[s]\times [n]}^{-\frac{1}{2}} h_x-H_j\Big)\Big\|_{L_p(\msf{S}_p)}^p.
\end{split}
\end{equation}
Now applying the upper bound of Lust-Piquard's Riesz transform inequality \eqref{eq:lust_piquard_riesz}, we have that 
\begin{equation}
\mathbb E \! \Big\|\sum_{(i,k)\in[s]\times[n]} \delta_{ik} \partial_{ik} \Big( \Delta_{[s]\times [n]}^{-\frac{1}{2}}h_x-H_j\Big)\Big\|_{L_p(\msf{S}_p)}^p \lesssim_p \Big\| \Delta_{[s]\times [n]}^{\frac{1}{2}} \Big( \Delta_{[s]\times [n]}^{-\frac{1}{2}}h_x-H_j\Big)\Big\|_{L_p(\msf{S}_p)}^p.
\end{equation}
Recalling the definition \eqref{eq:averaged_h} of $H_j$, since each averaging operator $\mathsf A_\Omega$ commutes with $\Delta_{[s]\times[n]}^\frac{1}{2}$, we have that 
\begin{equation}
\begin{split}
 \Big\| \Delta_{[s]\times [n]}^{\frac{1}{2}} \Big( \Delta_{[s]\times [n]}^{-\frac{1}{2}}h_x-H_j\Big)\Big\|_{L_p(\msf{S}_p)}^p & = \Big\| h_x- \Delta_{[s]\times [n]}^{\frac{1}{2}} \mathsf A_{\msf{R}_j^c}\Delta_{[s]\times [n]}^{-\frac{1}{2}} h_x \Big\|_{L_p(\msf{S}_p)}^p= \Big\| h_x-  \mathsf A_{\msf{R}_j^c} h_x \Big\|_{L_p(\msf{S}_p)}^p
\end{split}
\end{equation}
Finally, we average over $x\in\Z_{8m}^{s\times n}$  and argue like in the proof of Lemma \ref{lem:mgale_approx}.  Using the definition of $h_x$, translation invariance, Jensen's inequality, and the triangle inequality, we conclude that
\begin{equation*}
\begin{split}
  \mathbb E \!\Big\| h_x(\varepsilon) - \mathsf A_{\msf{R}_j^c} h_x (\varepsilon) \Big\|_{\msf{S}_p}^p &\leq 2^p \mathbb E\! \big\|f(x + 2 \varepsilon) - f\big(x + 2 \delta_{\msf{R}_j} + 2 \varepsilon_{\msf{R}_j^c}\big) \big\|_{\msf{S}_p}^p = 2^p \mathbb E\! \big\|f(x) - f\big(x + 2 \delta_{\msf{R}_j} - 2 \varepsilon_{\msf{R}_j}\big) \big\|_{\msf{S}_p}^p \\
 & \leq 4^p \mathbb E\! \big\|f(x) - f\big(x + \delta_{\msf{R}_j} - \varepsilon_{\msf{R}_j}\big) \big\|_{\msf{S}_p}^p \stackrel{\eqref{eq:76}}{\leq} 8^p   \mathbb E\! \big\|f\big(x+\delta_{\msf{R}_j}\big) - f(x) \big\|_{\msf{S}_p}^p.
\end{split}
\end{equation*}
Combining the chain of inequalities above completes the proof of the lemma.
\end{proof}


\subsection{Finishing the proof} We are now in a position to complete the proof of Theorem \ref{thm:rKS}.

\begin{proof}[Proof of Theorem \ref{thm:rKS}]
We shall prove that every function $f:\Z_{8m}^{s\times n}\to\msf{S}_p$ satisfies 
\begin{equation} \label{eq:goal-again-2}
\mb{E} \bigg\| f\Big(x+4m \sum_{j=1}^s e_{j k_j}\Big) - f(x) \bigg\|_{\msf{S}_p}^p \lesssim_p m^p \Big( \frac1n + \frac{s^{\frac{p}{2}-1}}{n^{\frac{p}{2}}} \Big) \sum_{j=1}^s \mb{E} \bigg\| f\Big(x+\sum_{k=1}^n \delta_k e_{jk}\Big)-f(x)\bigg\|_{\msf{S}_p}^p.
\end{equation} 
Recalling the notations \eqref{eq:e-eps},  $f_x(\e) = f(x+2\e)$, $\e\in\{-1,1\}^{s\times n}$, and using translation invariance on $\Z_{8m}^{s\times n}$,
\begin{equation}
\mb{E} \bigg\| f\Big(x+4m \sum_{j=1}^s e_{j k_j}\Big) - f(x) \bigg\|_{\msf{S}_p}^p = \mb{E} \bigg\| f\Big(x+4me_{\grk}+2\e\Big) - f(x+2\e) \bigg\|_{\msf{S}_p}^p = \mb{E} \Big\| f_{x+4me_{\grk}}(\e) - f_x(\e)\Big\|_{\msf{S}_p}^p.
\end{equation}
Then, by the triangle inequality, for every fixed $x, \e$ and ${\bf k}$ we have
\begin{equation}
\begin{split}
\Big\| f_{x+4me_{\grk}}(\e) - f_x(\e)\Big\|_{\msf{S}_p}^p \leq 
  3^{p-1} \Big(
    \Big\| \mathsf{A}_{\grk}f_{x+4me_{\grk}}(\varepsilon)-&f_{x+4me_{\grk}}(\varepsilon)\Big\|_{\msf{S}_p}^p 
  + \Big\|\mathsf{A}_{\grk}f_x(\varepsilon) - f_x(\varepsilon)\Big\|_{\msf{S}_p}^p
  \Big)
  \\ & + 3^{p-1}\Big\|\mathsf{A}_{\grk} f_{x+4me_{\grk}}(\varepsilon) - \mathsf{A}_{\grk}f_x(\varepsilon)\Big\|_{\msf{S}_p}^p.
  \end{split}
  \end{equation}
Since the first two terms  are equal in expectation due to translation invariance, this yields
\begin{equation} \label{eq:broke-S-and-A}
 \mb{E} \Big\| f_{x+4me_{\grk}}(\e) - f_x(\e)\Big\|_{\msf{S}_p}^p \leq  3^{p-1} \Big(2 \mb{E}\Big\|\mathsf{A}_{\grk}f_x(\varepsilon) - f_x(\varepsilon)\Big\|_{\msf{S}_p}^p +  \mb{E} \Big\|\mathsf{A}_{\grk} f_{x+4me_{\grk}}(\varepsilon) - \mathsf{A}_{\grk}f_x(\varepsilon)\Big\|_{\msf{S}_p}^p \Big).
\end{equation}

The first term can be readily controlled by the approximation Lemma \ref{lem:mgale_approx}, that is,
\begin{equation} \label{eq:bound-A-0}
\mb{E}\Big\|\mathsf{A}_{\grk}f_x(\varepsilon) - f_x(\varepsilon)\Big\|_{\msf{S}_p}^p \lesssim_p  s^{\frac{p}{2} - 1} \sum_{j=1}^s  \mathbb E \!\Big\|f\Big(x + \sum_{k=1}^{n}\delta_{k}e_{jk}\Big)-f(x)  \Big\|_{\msf{S}_p}^p.
\end{equation}
The condition $m\geq \min\big\{s^{\frac12-\frac1p}n^{\frac1p}, \sqrt{n}\big\}$ can be equivalently rewritten as
\begin{equation}
s^{\frac{p}{2}-1} \leq m^p\max \Big\{ \frac{1}{n}, \frac{s^{\frac{p}{2}-1}}{n^{\frac{p}{2}}} \Big\}.
\end{equation}
Thus \eqref{eq:bound-A-0} further gives
\begin{equation}\label{eq:bound-A}
\mb{E}\Big\|\mathsf{A}_{\grk}f_x(\varepsilon) - f_x(\varepsilon)\Big\|_{\msf{S}_p}^p \lesssim_p m^p \Big( \frac{1}{n} + \frac{s^{\frac{p}{2}-1}}{n^{\frac{p}{2}}} \Big) \sum_{j=1}^s  \mathbb E \!\Big\|f\Big(x + \sum_{k=1}^{n}\delta_{k}e_{jk}\Big)-f(x)  \Big\|_{\msf{S}_p}^p.
\end{equation}

To control the latter term in \eqref{eq:broke-S-and-A},  observe that $4m e_{\grk} = -4m\e_{\grk} \in\Z_{8m}^{s\times n}$ and thus by an application of the triangle inequality and translation invariance,
\begin{equation} \label{eq:use-tri}
\begin{split}
\mb{E} \Big\|\mathsf{A}_{\grk} f_{x+4me_{\grk}}(\varepsilon) & - \mathsf{A}_{\grk}f_x(\varepsilon)\Big\|_{\msf{S}_p}^p = \mb{E} \Big\|\mathsf{A}_{\grk} f_{x-4m\e_{\grk}}(\varepsilon) - \mathsf{A}_{\grk}f_x(\varepsilon)\Big\|_{\msf{S}_p}^p 
\\ & = \mb{E} \Big\| \sum_{\ell=1}^m \big(\mathsf{A}_{\grk} f_{x-4\ell \e_{\grk}}(\varepsilon) - \mathsf{A}_{\grk}f_{x-4(\ell-1)\e_{\grk}}(\varepsilon)\big)\Big\|_{\msf{S}_p}^p 
\\ & \leq m^{p-1} \sum_{\ell=1}^m \mb{E} \Big\|  \mathsf{A}_{\grk} f_{x-4\ell \e_{\grk}}(\varepsilon) - \mathsf{A}_{\grk}f_{x-4(\ell-1)\e_{\grk}}(\varepsilon)\Big\|_{\msf{S}_p}^p 
\\ & = m^p \mb{E} \Big\|  \mathsf{A}_{\grk} f_{x}(\varepsilon) - \mathsf{A}_{\grk}f_{x-4\e_{\grk}}(\varepsilon)\Big\|_{\msf{S}_p}^p.
\end{split}
\end{equation}
However,  we also have
\begin{equation}
\mathsf{A}_{\grk}f_{x-4\e_{\grk}}(\varepsilon) \stackrel{\eqref{eq:averaging_operators}}{=} \msf{S}_{\grk} f(x-4\e_{\grk}+2\e_{\grk}) =  \msf{S}_{\grk} f(x-2\e_{\grk}) = \mathsf{A}_{\grk}f_{x}(-\varepsilon).
\end{equation}
Plugging this into \eqref{eq:use-tri}, we deduce that
\begin{equation}
\mb{E} \Big\|\mathsf{A}_{\grk} f_{x+4me_{\grk}}(\varepsilon) - \mathsf{A}_{\grk}f_x(\varepsilon)\Big\|_{\msf{S}_p}^p \leq m^p  \mb{E} \Big\|  \mathsf{A}_{\grk} f_{x}(\varepsilon) - \mathsf{A}_{\grk}f_{x}(-\varepsilon)\Big\|_{\msf{S}_p}^p.
\end{equation}
Therefore, we  can apply Lemma \ref{lem:smoothing} to get
\begin{equation} \label{eq:bound-S}
\mb{E} \Big\|\mathsf{A}_{\grk} f_{x+4me_{\grk}}(\varepsilon) - \mathsf{A}_{\grk}f_x(\varepsilon)\Big\|_{\msf{S}_p}^p \lesssim_p m^p \Big(\frac{1}{n} + \frac{s^{\frac{p}{2}-1}}{n^{\frac{p}{2}}}\Big)\sum_{j=1}^s \mathbb E \!\Big\|f\!\Big(x + \sum_{k=1}^{n}\delta_{k}e_{jk}\Big) - f(x)  \Big\|_{\msf{S}_p}^p.
\end{equation}
Combining \eqref{eq:broke-S-and-A}, \eqref{eq:bound-A} and \eqref{eq:bound-S} completes the proof of \eqref{eq:goal-again-2}.
\end{proof}

\begin{remark}
Note that Theorem \ref{thm:rKS} for $p=2$ can also be proven by elementary means, using the Walsh expansion in the finite group $\Z_{8m}^{s\times n}$, similarly to the argument given in \cite[Section~3]{MN08} for metric cotype.
\end{remark}


\section{Further remarks and applications} \label{sec:5}

\subsection{Nonembeddability} 

The reverse Kwapie\'n--Sch\"utt inequalities serve as an obstruction to the embeddability of matrix grids as shown in the following proposition.

\begin{proposition} \label{prop:embed}
Fix $p\geq2$ and let $(\MM,d_\MM)$ be a reverse KS$_p$ metric space with constant $\Gamma>0$. Then, for every $s,n \in\N$ and $m$ the scaling parameter in \eqref{eq:rKS-def}, for every $a,b\in[1,\infty]$, we have
\begin{equation}
c_\MM\big( [8m]^{s\times 2n}, \|\cdot\|_{\ell_a^s(\ell_b^{2n})} \big) \gtrsim \frac{1}{\Gamma} \ \min\big\{ s^{\frac1a-\frac1p} n^{\frac1p-\frac1b}, s^{\frac1a-\frac12} n^{\frac12-\frac1b}  \big\}.
\end{equation}
\end{proposition}

\begin{proof}
We start by a modification of \cite[Lemma~3.1]{NS16-Xp} to treat matrix norms.  We will prove that exists a mapping $h:\Z_{2m}^{s\times n} \to [8m]^{s\times 2n}$ such that for every $x,y\in\Z_{2m}^{s\times n}$,
\begin{equation} \label{eq:h-embed}
2m \|x-y\|_{\ell_a^{s}(\ell_b^{n}(\C))} \leq \big\|h(x)-h(y)\big\|_{\ell_a^{s}(\ell_b^{2n})} \leq (4\sqrt2+1)m  \|x-y\|_{\ell_a^{s}(\ell_b^{n}(\C))},
\end{equation}
where we identify $\Z_{2m}$ with $\{e^{\frac{\pi i x}{m}}: \ x\in\Z\}$ inside $\C$. For each $x\in\Z_{2m}$, let $A_{2m}(x) \in [8m]^2$ be obtained by rounding each coordinate of $4m(1+i)+4m x$ to the nearest integer, i.e.~$A_{2m}(x) = (a_{2m}(x), b_{2m}(x))$ with
\begin{equation}
\big| 4m + 4m\cos\big(\tfrac{\pi x}{m}\big) - a_{2m}(x)\big| \leq \tfrac12 \qquad \mbox{and} \qquad \big| 4m + 4m\sin\big(\tfrac{\pi x}{m}\big) - b_{2m}(x)\big| \leq \tfrac12.
\end{equation}
Let $x,y\in \Z_{2m}$ be distinct. Then, by the rounding property
\begin{equation}
\big\| A_{2m}(x)-A_{2m}(y)\big\|_{\ell_\infty^2} \geq \big\| 4m(1+i) + 4m x - 4m(1+i) - 4my\big\|_{\ell_\infty^2} - 1 \geq \frac{4m}{\sqrt2} |x-y| - 1 > 2m |x-y|,
\end{equation}
where we used that $|x-y| \geq |e^{\frac{\pi i }{m}}-1| \geq \frac{2}{m}$.  On the other hand, again by rounding,
\begin{equation*}
\big\| A_{2m}(x)-A_{2m}(y)\big\|_{\ell_1^2} \leq \big\| 4m(1+i) + 4m x - 4m(1+i) - 4my\big\|_{\ell_1^2} + 2 \leq 4\sqrt{2}m |x-y|  +2 \leq (4\sqrt2+1)m |x-y|.
\end{equation*}
Since $\|\cdot\|_{\ell_\infty^2} \leq \|\cdot\|_{\ell_b^2} \leq \|\cdot\|_{\ell_1^2}$, for every $x,y\in\Z_{2m}$ we have
\begin{equation} \label{eq:A-embed}
2m|x-y| \leq \big\| A_{2m}(x)-A_{2m}(y)\big\|_{\ell_b^2}  \leq (4\sqrt2+1)m |x-y|. 
\end{equation}
Now consider the map $h:\Z_{2m}^{s\times n} \to [8m]^{s\times 2n}$ given by
\begin{equation}
\forall \ x=(x_{jk})_{\substack{j=1,\ldots,s\\ k=1,\ldots,n}} \in\Z_{2m}^{s\times n},\qquad h(x)_{jk} = A_{2m}(x_{jk}) \in [8m]^2.
\end{equation}
The desired property \eqref{eq:h-embed} of the embedding $h$ then follows readily from \eqref{eq:A-embed}.

Suppose that $\varphi:[8m]^{s\times 2n}\to \MM$ is a function satisfying
\begin{equation}
\forall \ u,v\in[8m]^{s\times 2n},\qquad \sigma \|u-v\|_{\ell_a^s(\ell_b^{2n})} \leq d_\MM\big(\varphi(u),\varphi(v)\big) \leq \sigma D \|u-v\|_{\ell_a^s(\ell_b^{2n})},
\end{equation}
for some $\sigma>0$ and $D\geq1$.  Then, consider the map $f = \varphi \circ h : \Z_{2m}^{s\times n}\to\MM$ for which \eqref{eq:rKS-def} gives
\begin{equation}
\mb{E} d_\MM\bigg(f\Big(x+m \sum_{j=1}^s e_{j k_j}\Big) - f(x) \bigg)^p \leq (\Gamma m)^p \Big( \frac1n + \frac{s^{\frac{p}{2}-1}}{n^{\frac{p}{2}}} \Big) \sum_{j=1}^s \mb{E} d_\MM\bigg( f\Big(x+\sum_{k=1}^n \delta_k e_{jk}\Big)-f(x)\bigg)^p.
\end{equation}
By the Lipschitz conditions for $\varphi$ and $h$,  for each $x\in\Z_{2m}^{s\times n}$ and $\delta\in\{-1,1\}^n$ we have
\begin{equation*}
d_\MM\bigg( f\Big(x+\sum_{k=1}^n \delta_k e_{jk}\Big)-f(x)\bigg) \leq (4\sqrt2+1)\sigma m D \Big\|\Big(x+ \sum_{k=1}^n \delta_k e_{jk} \Big)- x\Big\|_{\ell_a^s(\ell_b^n(\C))} = (4\sqrt2+1)\sigma n^{\frac1b}m\big| e^{\frac{\pi i}{m}} - 1\big| D.
\end{equation*}
Similarly, by the reverse Lipschitz conditions, for every $x\in\Z_{2m}^{s\times n}$ and ${\bf k}:[s]\to[n]$,
\begin{equation}
d_\MM\bigg(f\Big(x+m \sum_{j=1}^s e_{j k_j}\Big) - f(x) \bigg) \geq 2\sigma m \Big\| \Big(x+m \sum_{j=1}^s e_{j k_j}\Big) - x \Big\|_{\ell_a^s(\ell_b^n(\C))} = 2\sigma s^{\frac{1}{a}} m.
\end{equation}
Combining all the above, we deduce that
\begin{equation}
2\sigma s^{\frac{1}{a}} m \leq 2(4\sqrt2+1)\Gamma \sigma s^{\frac1p} n^{\frac1b} \max\Big\{\frac{1}{n^{\frac1p}}, \frac{s^{\frac12-\frac1p}}{n^{\frac12}} \Big\} m^2 \big| e^{\frac{\pi i}{m}} - 1\big|  D,
\end{equation}
which yields the desired lower bound for the distortion since $m| e^{\frac{\pi i}{m}} - 1| \leq\pi$.
\end{proof}

We are now ready to prove the main geometric result of this work.

\begin{proof} [Proof of Theorem \ref{thm:embed}]
Suppose first that $m\geq 64\lceil \min\{s^{\frac12-\frac1p}n^{\frac1p}, \sqrt{n}\}\rceil$. Then, combining Theorem \ref{thm:rKS} with Proposition \ref{prop:embed} for $a=1$ and $b=\infty$,  we deduce that
\begin{equation}
c_{\msf{S}_p} \big( [m]^{s\times n}, \|\cdot\|_{\ell_1^s(\ell_\infty^n)}\big) \gtrsim_p \min\big\{ s^{1-\frac1p}n^{\frac1p}, \sqrt{sn} \big\},
\end{equation}
which is the desired lower bound.  To prove that this bound is attained,  recall first that there exists an isometric embeding $\mathfrak{j}_{2\to p}: \ell_2 \to L_p$ by \cite{Kad58}. Therefore, denoting by $\msf{id}_r: \ell_1^s(\ell_\infty^n) \to \ell_r^{sn}$ the identity map,
\begin{equation*}
c_{L_p} \big( [m]^{s\times n}, \|\cdot\|_{\ell_1^s(\ell_\infty^n)}\big) \leq c_{L_p} \big( \ell_1^s(\ell_\infty^n)\big) \leq \min \big\{ \big\| \msf{id}_p\big\| \big\|\msf{id}_p^{-1}\big\|,  \big\|\mathfrak{j}_{2\to p} \msf{id}_2\big\|, \big\|(\mathfrak{j}_{2\to p} \msf{id}_2)^{-1}\big\|  \big\} = \min\big\{ s^{1-\frac1p}n^{\frac1p}, \sqrt{sn} \big\}.
\end{equation*}
This completes the proof since $c_{L_p}(\MM) \leq c_{\msf{S}_p}(\MM)$ for every finite metric space $\MM$.

Assume now that $m<64 \lceil \min\{s^{\frac12-\frac1p}n^{\frac1p}, \sqrt{n}\}\rceil$.  We shall distinguish a few cases. If $s\geq n$, our assumption gives $m^2 < 2^{13} n$. Thus, $[m]^{s\times n}$ contains $[m]^{s \times n_\ast}$ with $n_\ast=\frac{m^2}{2^{13}}$ so by Theorem \ref{thm:rKS} and Proposition \ref{prop:embed},
\begin{equation}
c_{\msf{S}_p}\big( [m]^{s\times n}, \|\cdot\|_{\ell_1^s(\ell_\infty^n)}\big) \geq c_{\msf{S}_p}\big( [m]^{s\times n_\ast}, \|\cdot\|_{\ell_1^s(\ell_\infty^{n_\ast})}\big) \gtrsim_p \min\big\{ s^{1-\frac1p} m^{\frac2p}, s^{\frac12} m \big\} = s^{\frac{1}{2}}m,
\end{equation}
since $s\geq n\geq m^2$. To see that this bound is attained, consider a simplex $\{e_x\}_{x\in[m]^{n}} \subseteq \ell_2$, i.e.~a set of points with $\|e_x-e_y\|_{\ell_2} = {\bf 1}_{x\neq y}$. Define the map $\varphi: [m]^{s\times n}\to \ell_2^s(\ell_2) \equiv \ell_2$ given by $\varphi(x)=(e_{x_1},\ldots,e_{x_s})$, where $x\in[m]^{s\times n}$ is given by $x^\top = (x_1,\ldots,x_s)$ with $x_j \in [m]^n$. Finally, let $\psi:[m]^{s\times n}\to L_p$ be $\psi = \mathfrak{j}_{2\to p}\circ\varphi$ so that
\begin{equation}
\big\|\psi(x)-\psi(y)\|_{L_p} = \big\|\varphi(x)-\varphi(y)\|_{\ell_2} = \bigg( \sum_{j=1}^s \|e_{x_j}-e_{y_j}\|_{\ell_2}^2\bigg)^{\frac12} = \bigg( \sum_{j=1}^s {\bf 1}_{x_j\neq y_j} \bigg)^{\frac12},
\end{equation}
for every $x,y\in[m]^{s\times n}$. Thus, since $\|x_j-y_j\|_{\ell_\infty^n} \leq m {\bf 1}_{x_j\neq y_j}$, we have the two-sided bound
\begin{equation} \label{eq:psi-emb}
\begin{split}
\big\|\psi(x)-\psi(y)\|_{L_p} \leq \sum_{j=1}^s {\bf 1}_{x_j\neq y_j} & \leq \sum_{j=1}^s \|x_j-y_j\|_{\ell_\infty^n} = \|x-y\|_{\ell_1^s(\ell_\infty^n)} 
\\ & \leq s^{\frac{1}{2}} \bigg(\sum_{j=1}^s \|x_j-y_j\|_{\ell_\infty^n}^2 \bigg)^{\frac12} \leq s^{\frac12}m \big\|\psi(x)-\psi(y)\|_{L_p},
\end{split}
\end{equation}
which shows that $c_{L_p}([m]^{s\times n},\|\cdot\|_{\ell_1^s(\ell_\infty^n)}) \leq s^{\frac12}m$.

If on the other hand $s\leq n$, our assumption becomes $m < 64 \lceil s^{\frac12-\frac1p}n^{\frac1p} \rceil$.  Assuming additionally that $m\geq \sqrt{s}$,  consider the parameter
\begin{equation}
n_\ast \eqdef \big(\tfrac{m}{128}\big)^p s^{-(\frac{p}{2}-1)} \leq n.
\end{equation}
Then $[m]^{s\times n}$ contains $[m]^{s\times n_\ast}$ and thus Theorem \ref{thm:rKS} and Proposition \ref{prop:embed} give
\begin{equation}
c_{\msf{S}_p}\big( [m]^{s\times n}, \|\cdot\|_{\ell_1^s(\ell_\infty^n)}\big) \geq c_{\msf{S}_p}\big( [m]^{s\times n_\ast}, \|\cdot\|_{\ell_1^s(\ell_\infty^{n_\ast})}\big) \gtrsim_p \min\Big\{ s^{\frac{1}{2}}m, \frac{m^{\frac{p}{2}}}{s^{\frac{p}{4}-1}}\Big\} = s^{\frac{1}{2}}m,
\end{equation}
since $m\geq \sqrt{s}$.  This bound is again attained by the embedding $\psi$ because of  \eqref{eq:psi-emb}. Finally, if $m\leq\sqrt{s}$ we also have $m\leq \sqrt{n}$ and therefore the grid $[m]^{s\times n}$ contains $[m]^{s\times m^2}$. Arguing as before, we have
\begin{equation}
c_{\msf{S}_p}\big( [m]^{s\times n}, \|\cdot\|_{\ell_1^s(\ell_\infty^n)}\big) \geq c_{\msf{S}_p}\big( [m]^{s\times m^2}, \|\cdot\|_{\ell_1^s(\ell_\infty^{m^2})}\big) \gtrsim_p \min\big\{ s^{1-\frac1p} m^{\frac2p}, s^{\frac12} m \big\} = s^{\frac{1}{2}}m,
\end{equation}
since $s\geq m^2$.  The embedding \eqref{eq:psi-emb} completes the proof. A similar argument proves the optimality of Proposition \ref{prop:embed} for $L_p$ and $\msf{S}_p$ targets in the ranges $a<2<b$ and $a<p<b$.
\end{proof}

\begin{remark}
The optimal distortion of matrix subgrids of $\ell_2^n(\ell_p^n)$ into $L_p$ and $\msf{S}_p$, where $p\geq2$, was previously established in \cite{EN26-uniform} (see also \cite[Chapter~3]{Esk19}) via the metric $X_p$ inequalities of \cite{NS16-Xp,Nao16}. This approach is specific to the matrix norm $\ell_2(\ell_p)$ and cannot recover the more general setting treated here.
\end{remark}


\subsection{Optimality of scaling}

In this section, we observe that the scaling obtained in Theorem \ref{thm:rKS} for the reverse Kwapie\'n--Sch\"utt inequality is optimal even for scalar-valued functions.

\begin{proposition} \label{prop:scaling}
Fix $p\geq2$, $\Gamma>0$ and $s,n,m\in\N$. If every function $f:\Z_{2m}^{s\times n}\to \R$ satisfies
\begin{equation} \label{eq:for-scaling}
\mb{E} \bigg| f\Big(x+m \sum_{j=1}^s e_{j k_j}\Big) - f(x) \bigg|^p \leq (\Gamma m)^p \Big( \frac1n + \frac{s^{\frac{p}{2}-1}}{n^{\frac{p}{2}}} \Big) \sum_{j=1}^s \mb{E} \bigg| f\Big(x+\sum_{k=1}^n y_k e_{jk}\Big)-f(x)\bigg|^p,
\end{equation}
then   $m\gtrsim \frac1\Gamma \min\big\{s^{\frac12-\frac1p}n^{\frac1p},\sqrt{n}\big\}$.
\end{proposition}

\begin{proof}
Even though one can write an explicit function $f$ justifying the optimality of the scaling factor of Theorem \ref{thm:rKS}, we shall argue geometrically. Suppose that \eqref{eq:for-scaling} holds true for every scalar-valued function. Then, by straightforward tensorization, the same holds for an arbitrary $f:\Z_{2m}^{s\times n}\to L_p$ with values in $L_p$. By the distortion bounds of Proposition \ref{prop:embed}, this implies that
\begin{equation}
c_{L_p}\big( [8m]^{s\times 2n}, \|\cdot\|_{\ell_1^s(\ell_\infty^{2n})} \big) \gtrsim \frac{1}{\Gamma} \ \min\big\{ s^{1-\frac1p} n^{\frac1p}, \sqrt{sn}  \big\}.
\end{equation}
However, the embedding $\psi:[8m]^{s\times 2n} \to L_p$ of \eqref{eq:psi-emb} has bi-Lipschitz distortion at most $8s^{\frac12}m$ and thus
\begin{equation}
8s^{\frac12}m \gtrsim \frac{1}{\Gamma} \ \min\big\{ s^{1-\frac1p} n^{\frac1p}, \sqrt{sn}  \big\}.
\end{equation}
This is equivalent to the conclusion of the Proposition.
\end{proof}

\begin{remark}
We are not aware of a general statement showing that a reverse KS$_p$ normed space is also a reverse KS$_p$ metric space with the optimal scaling shown for $L_p$ and $\msf{S}_p$. The proof of Theorem \ref{thm:rKS} additionally uses that these spaces admit an equivalent 2-uniformly smooth norm. If every reverse KS$_p$ space had this property, this would strengthen Proposition \ref{prop:type-cotype}. The fact that reverse KS$_p$ normed spaces are also reverse KS$_p$ metric spaces with a \emph{suboptimal} scaling parameter $m$ follows from adaptations of the general smoothing and approximation machinery of \cite{MN08,NS16-Xp}.
\end{remark}


\subsection{Type and cotype} In this section we study the relation of the reverse Kwapie\'n--Sch\"utt inequalities with other local invariants, primarily type and cotype.

\begin{proof} [Proof of Proposition \ref{prop:type-cotype}]
{\bf (i)} Choosing $s=1$ in \eqref{eq:rKS-lin}, we see that for every collection of vectors $\{\v_k\}_{k=1}^n$ in $X$,
\begin{equation}
\frac{1}{n} \sum_{k=1}^n \|\v_k\|_X^p = \mb{E} \|\v_{k_1}\|_X^p \lesssim_X \frac{1}{n} \mb{E} \Big\| \sum_{k=1}^n \delta_k \v_k \Big\|_X^p,
\end{equation}
which coincides with Rademacher cotype $p$. On the other hand, choosing $n=1$ in \eqref{eq:rKS-lin}, we see that for every collection $\{\v_j\}_{j=1}^s$ of \emph{unit} vectors in $X$, we have
\begin{equation}
\mb{E} \Big\| \sum_{j=1}^s \e_j \v_{j} \Big\|_{X}^p \lesssim_X s^{\frac{p}{2}-1} \sum_{j=1}^s \|\v_j\|_X^p = s^{\frac{p}{2}}.
\end{equation}
Therefore, by Kahane's inequality \cite[Section~12.8]{Gar07},
\begin{equation}
\mb{E} \Big\| \sum_{j=1}^s \e_j \v_{j} \Big\|_{X}^2 \lesssim \bigg(\mb{E} \Big\| \sum_{j=1}^s \e_j \v_{j} \Big\|_{X}^p\bigg)^{\frac{2}{p}} \lesssim_X s.
\end{equation}
This coincides with the Rademacher type 2 condition for unit vectors which, by a result of Pisier recorded in \cite{Jam78}, implies that $X$ has Rademacher type 2. Finally, the fact that spaces of type 2 and cotype 2 are isomorphic to Hilbert space is the content of Kwapie\'n's theorem \cite{Kwa72}.

\smallskip

\noindent {\bf (ii)} To prove that $\ell_2(\ell_p)$ has type 2, observe that $\ell_p$ has type 2 for $p\geq2$ and this property is obviously preserved by $\ell_2$-sums. On the other hand, given $\v_1,\ldots,\v_n\in\ell_2(\ell_p)$, Minkowski's inequality gives
\begin{equation}
\begin{split}
\sum_{i=1}^n \|\v_i\|_{\ell_2(\ell_p)}^p & = \sum_{i=1}^n \Bigg( \sum_{k=1}^\infty \Bigg( \sum_{\ell=1}^\infty |\v_i(k,\ell)|^p \Bigg)^{\frac{2}{p}} \Bigg)^{\frac{p}{2}} \leq  \Bigg( \sum_{k=1}^\infty \Bigg( \sum_{\ell=1}^\infty  \sum_{i=1}^n |\v_i(k,\ell)|^p \Bigg)^{\frac{2}{p}} \Bigg)^{\frac{p}{2}} 
\\ & \leq  \Bigg( \sum_{k=1}^\infty \Bigg( \sum_{\ell=1}^\infty \Bigg( \mb{E} \bigg| \sum_{i=1}^n \e_i \v_i(k,\ell) \bigg|^2 \Bigg)^{\frac{p}{2}} \Bigg)^{\frac{2}{p}} \Bigg)^{\frac{p}{2}} \leq  \Bigg( \sum_{k=1}^\infty \mb{E} \Bigg( \sum_{\ell=1}^\infty  \bigg| \sum_{i=1}^n \e_i \v_i(k,\ell) \bigg|^p \Bigg)^{\frac{2}{p}} \Bigg)^{\frac{p}{2}} 
\\ & \leq \mb{E} \Bigg( \sum_{k=1}^\infty\Bigg( \sum_{\ell=1}^\infty  \bigg| \sum_{i=1}^n \e_i \v_i(k,\ell) \bigg|^p \Bigg)^{\frac{2}{p}} \Bigg)^{\frac{p}{2}}  = \mb{E} \Big\| \sum_{i=1}^n \e_i \v_i\Big\|_{\ell_2(\ell_p)}^p.
\end{split}
\end{equation}
Thus $\ell_2(\ell_p)$ has cotype $p$. The fact that it is not a reverse KS$_p$ space follows from Proposition \ref{prop:embed}.
\end{proof}

\begin{remark}
We note in passing that, a similar argument was used in \cite{EN26-uniform} (see also \cite[Chapter~3]{Esk19}) to show that a normed space has type 2 and cotype $p$ if and only if it satisfies the reverse $X_p$ inequality of \cite{NS16-Xp}. In this terminology, Proposition \ref{prop:type-cotype} shows that the reverse Kwapie\'n--Sch\"utt inequality with exponent $p$  implies the reverse $X_p$ inequality, but the converse does not hold.
\end{remark}

\begin{remark}
An identical argument shows that a reverse KS$_p$ metric space has metric cotype $p$ and the power $p$ version scaled Enflo type 2 \cite{MN07}. We omit the straightforward proof.
\end{remark}


\subsection{A remark on  symmetric structures} \label{sec:1symm}

We mentioned the important work \cite{JMST79} which classified up to isomorphism all the symmetric basic sequences in $L_p$, where $p>2$. Despite the fact that the standard matrix basis of the space $\ell_1^n(\ell_\infty^n)$ is not symmetric, one cannot a priori conclude from this that it does not admit a different symmetric basis. As it turns out, $\ell_1^n(\ell_\infty^n)$ is far from all symmetric spaces in the sense that
\begin{equation} \label{eq:limit}
\lim_{n\to\infty} \inf\big\{d_{BM}\big(\ell_1^n(\ell_\infty^n), E\big) : \ E \mbox{ is 1-symmetric}\big\} = \infty.
\end{equation}
As we were not able to locate this result in the literature, we present here its relatively simple proof, without attempting to optimize the asymptotics of the sequence.

\begin{proof} [Proof of \eqref{eq:limit}]
Let $(E,\|\cdot\|_E)$ be an $n^2$-dimensional normed space with a normalized 1-symmetric basis $\{e_\ell\}_{\ell=1}^{n^2}$ and denote by $D_E=d_{BM}(\ell_1^n(\ell_\infty^n), E)$.  Moreover, denote by $\varphi(m) = \|e_1+\cdots+e_m\|_E$ and observe that the 1-symmetry of the basis implies that $m\mapsto \varphi(m)$ is nondecreasing and $m\mapsto \varphi(m)/m$ is nonincreasing. Since $\ell_1^n(\ell_\infty^n)$ is a space with enough symmetries in the sense of \cite{GG71}, a theorem of Benyamini and Gordon \cite{BG81} (see also \cite[Proposition~16.4]{TJ89}) combined with \cite[Lemma~40.2]{TJ89} shows that
\begin{equation} \label{eq:1-symm-obst}
\begin{split}
n = \big\| \msf{id}: \ell_1^n(\ell_\infty^n)\to \ell_2^{n^2} \big\| \cdot \big\| \msf{id}: \ell_2^{n^2}\to \ell_1^n(\ell_\infty^n) \big\|  = d_{BM}\big( \ell_1^n&(\ell_\infty^n), \ell_2^{n^2}\big) \leq D_E d_{BM}\big(E,\ell_2^{n^2}\big) 
\\ & \lesssim  D_E (1+\log n)^2\ \max_{\ell\in[n^2]} \frac{\varphi(\ell)}{\sqrt \ell}\ \max_{\ell'\in[n^2]} \frac{\sqrt \ell'}{\varphi(\ell')}. 
\end{split}
\end{equation}
Let $\ell, \ell'\in[n^2]$ be the indices on which the maxima are attained. We distinguish two cases.

\smallskip

\noindent $\bullet$ \emph{Suppose that $\ell \leq \ell'$.} Then, the monotonicity of $\varphi$ gives $\varphi(\ell) \leq \varphi(\ell')$ and thus
\begin{equation} \label{eq:1-symm-van}
n \lesssim D_E (1+\log n)^2 \sqrt{\frac{\ell'}{\ell}}.
\end{equation}
Combining this with the monotonicity of $m\mapsto\varphi(m)/m$ and multiplying gives
\begin{equation}
\varphi(n^2) \leq \frac{n^2}{\ell'} \varphi(\ell') \stackrel{\eqref{eq:1-symm-obst}\wedge\eqref{eq:1-symm-van}}{\lesssim} D_E^2 (1+\log n)^4 \frac{\varphi(\ell)}{\ell} \leq D_E^2 (1+\log n)^4,
\end{equation}
since $\varphi(\ell)\leq \ell$. Therefore, for a vector $x\in\R^{n^2}$, by Kahane's contraction principle
\begin{equation}
\|x\|_{\ell_\infty^{n^2}} \leq \Big\| \sum_{u=1}^{n^2} x_u e_u\Big\|_E \leq \|x\|_{\ell_\infty^{n^2}} \Big\| \sum_{u=1}^{n^2} e_u\Big\|_E = \varphi(n^2) \|x\|_{\ell_\infty^{n^2}} \lesssim D_E^2 (1+\log n)^4 \|x\|_{\ell_\infty^{n^2}}.
\end{equation}
In other words, $d_{BM}(E, \ell_\infty^{n^2}) \lesssim D_E^2 (1+\log n)^4$. However, $\ell_\infty^{n^2}$ is $e$-isomorphic to $\ell_{2\log n}^{n^2}$ and $\ell_p$ has type 2 constant at most $\sqrt{p}$ for $p>2$. To conclude, this gives
\begin{equation}
\sqrt{n} = T_2\big(\ell_1^n\big)\leq T_2\big(\ell_1^n(\ell_\infty^n)\big) \leq D_E T_2(E) \lesssim D_E^3 (1+\log n)^4 T_2\big(\ell_\infty^{n^2}\big) \lesssim D_E^3 (1+\log n)^{9/2},
\end{equation}
which becomes $D_E \gtrsim n^{1/6}  (1+\log n)^{-3/2}$ and yieds \eqref{eq:limit}.
\smallskip

\noindent $\bullet$ \emph{Suppose that $\ell>\ell'$.} Then, the monotonicity of $m\mapsto\varphi(m)/m$ gives $\varphi(\ell) \leq \ell \varphi(\ell')/\ell'$ and thus
\begin{equation} \label{eq:van2}
n \lesssim D_E (1+\log n)^2 \sqrt{\frac{\ell}{\ell'}}.
\end{equation}
Combining this with the monotonicity of $\varphi$ and multiplying gives
\begin{equation} \label{eq:symm2}
\varphi(n^2) \geq \varphi(\ell) \stackrel{\eqref{eq:1-symm-obst}\wedge\eqref{eq:van2}}{\geq} \frac{n^2}{D_E^2(1+\log n)^4} \varphi(\ell') \geq \frac{n^2}{D_E^2(1+\log n)^4},
\end{equation}
since $\varphi(\ell')\geq1$. Now, a simple averaging argument gives the identity (see also \cite[p.~335]{TJ89}) 
\begin{equation}
\varphi(n^2)  \Big\| \sum_{u=1}^{n^2} e_u\Big\|_{E^\ast} = \Big\| \sum_{u=1}^{n^2} e_u\Big\|_E  \Big\| \sum_{u=1}^{n^2} e_u\Big\|_{E^\ast} = n^2.
\end{equation}
Thus \eqref{eq:symm2} becomes
\begin{equation}
\Big\| \sum_{u=1}^{n^2} e_u\Big\|_{E^\ast} \lesssim D_E^2 (1+\log n)^4.
\end{equation}
Therefore, for a vector $x\in\R^{n^2}$, by Kahane's contraction principle
\begin{equation}
\begin{split}
\|x\|_{\ell_1^{n^2}} \geq \Big\| \sum_{u=1}^{n^2} x_u e_u\Big\|_E & = \sup\Bigg\{ \sum_{u=1}^{n^2} x_u y_u: \ \Big\| \sum_{u=1}^{n^2} y_u e_u\Big\|_{E^\ast}\leq 1\Bigg\} 
\\ & \geq\sup\Bigg\{ \sum_{u=1}^{n^2} x_u y_u: \ \|y\|_{\ell_\infty^{n^2}} \leq \Big\| \sum_{u=1}^{n^2} e_u\Big\|_{E^\ast}^{-1} \Bigg\}  \gtrsim \frac{\|x\|_{\ell_1^{n^2}}}{D_E^2 (1+\log n)^4}.
\end{split}
\end{equation}
In other words, $d_{BM}(E, \ell_1^{n^2}) \lesssim D_E^2 (1+\log n)^4$. However, $\ell_1$ has cotype 2 and this gives
\begin{equation}
\sqrt{n} = C_2\big(\ell_\infty^n\big)\leq C_2\big(\ell_1^n(\ell_\infty^n)\big) \leq D_E C_2(E) \lesssim D_E^3 (1+\log n)^4 C_2(\ell_1) \asymp D_E^3 (1+\log n)^{4},
\end{equation}
which becomes $D_E \gtrsim n^{1/6}  (1+\log n)^{-4/3}$ and yieds \eqref{eq:limit}.
\end{proof}


\subsection{A multiscale inequality} A straightforward repetition of the methods of this paper proves the following multiscale variant of the reverse Kwapie\'n--Sch\"utt inequality in $L_p$.

\begin{theorem}
Fix $p\geq2$. For any $m,s,n_1,\ldots,n_s \in\N$, every $f:\prod_{j=1}^s\Z_{8m}^{n_j} \to L_p$ satisfies
\begin{equation} \label{eq:multiscale}
\begin{split}
\mb{E} \bigg\| f\Big(x+&4m \sum_{j=1}^s e_{j k_j}\Big) - f(x) \bigg\|_{L_p}^p  \lesssim_p \mb{E} \bigg( \sum_{j=1}^s \bigg\| f\Big(x+\sum_{k=1}^n \delta_k e_{jk}\Big)-f(x)\bigg\|_{L_p}^2 \bigg)^{\frac{p}{2}}+
\\ & +m^p \Bigg( \sum_{j=1}^s \frac{1}{n_j} \mb{E} \bigg\| f\Big(x+\sum_{k=1}^n \delta_k e_{jk}\Big)-f(x)\bigg\|_{L_p}^p + \bigg( \sum_{j=1}^s \frac{1}{n_j} \bigg( \mb{E} \bigg\| f\Big(x+\sum_{k=1}^n \delta_k e_{jk}\Big)-f(x)\bigg\|_{L_p}^p \bigg)^{\frac{2}{p}} \bigg)^{\frac{p}{2}}\Bigg),
\\ &
\end{split}
\end{equation}
where the expectations are with respect to $x\in\prod_{j=1}^s\Z_{8m}^{n_j}$, $\delta\in\{-1,1\}^n$ and $k_j\in[n_j]$, where $j\in[s]$, all being chosen uniformly and independently of each other.
\end{theorem}

The linear counterpart of the multiscale inequality \eqref{eq:multiscale} yields a tight upper bound for the $L_p$-distortion of the $\ell_1$ sum of $\ell_\infty^{n_j}$,  denoted by $\big( \bigoplus_{j=1}^s \ell_\infty^{n_j}\big)_1$, which generalizes the bounds in \eqref{eq:embed-linear}. As the derivation requires one additional trick, we include it in full.

\begin{corollary}
Fix $p\geq2$. For any $s,n_1,\ldots,n_s \in\N$, we have
\begin{equation*} \label{eq:multiscale-distortion}
c_{L_p}\Big(\Big( \bigoplus_{j=1}^s \ell_\infty^{n_j}\Big)_1\Big) \asymp_p \min\Big\{\Big(\sum_{j\in S} n_j^{\frac{1}{p-1}} \Big)^{\frac{p-1}{p}}+\Big(\sum_{j\notin S} n_j\Big)^{\frac12}: \ S \mbox{ is a subset of } [s]\Big\}.
\end{equation*}
\end{corollary}

\begin{proof}
Let $Z=\big( \bigoplus_{j=1}^s \ell_\infty^{n_j}\big)_1$ and suppose that $T:Z\to L_p$ is a linear operator such that
\begin{equation} \label{eq:T-disto}
\forall \ z\in Z,\qquad \|z\|_Z \leq \|Tz\|_{L_p} \leq D \|z\|_Z.
\end{equation}
The linear analogue of \eqref{eq:multiscale} asserts that for every vectors $\v_{jk}\in L_p$, where $j\in[s]$ and $k\in[n_j]$,
\begin{equation}
\mb{E} \Big\| \sum_{j=1}^s \e_j \v_{jk_j} \Big\|_{L_p}^p \lesssim_p \sum_{j=1}^s \frac{1}{n_j} \mb{E}\Big\| \sum_{k=1}^n \delta_k \v_{jk}\Big\|_{X}^p + \bigg( \sum_{j=1}^s \frac{1}{n_j} \mb{E}\Big\| \sum_{k=1}^n \delta_k \v_{jk}\Big\|_{L_p}^2 \bigg)^{\frac{p}{2}}
\end{equation}
where the expectations are with respect to $\e\in\{-1,1\}^s$,   $\delta\in\{-1,1\}^n$ and $k_j\in[n_j]$, where $j\in[s]$, all being chosen uniformly at random and indendently of each other. Applying this inequality to the vectors $\v_{jk} = \alpha_j Te_{jk}\in L_p$, where $\alpha_j \in\R$ and using \eqref{eq:T-disto}, gives
\begin{equation}
\Big(\sum_{j=1}^s \alpha_j\Big)^p \lesssim_p D^p\Bigg( \sum_{j=1}^s \frac{|\alpha_j|^p}{n_j} + \bigg(\sum_{j=1}^s \frac{\alpha_j^2}{n_j}\bigg)^{\frac{p}{2}} \Bigg).
\end{equation}
Denoting by $\tau$ the measure on $[s]$ with $\tau(j) = n_j^{-1}$, this inequality can be rewritten as
\begin{equation}
D\gtrsim_p \ \sup_{\alpha \neq 0}\ \frac{\sum_{j=1}^s \alpha_j}{\max\{\|\alpha\|_{\ell_p(\tau)}, \|\alpha\|_{\ell_2(\tau)}\}} = \msf{N}^\ast(1,\ldots,1),
\end{equation}
where $\msf{N}$ is the norm $\max\{\|\cdot\|_{\ell_p(\tau)}, \|\cdot\|_{\ell_2(\tau)}\}$. By the standard duality between sums and intersections of normed spaces \cite[Theorem~2.7.1]{BL76}, $\msf{N}^\ast$ is given by
\begin{equation}
\msf{N}^\ast(1,\ldots,1) = \inf\big\{ \|a\|_{\ell_q(\tau)} + \|b\|_{\ell_2(\tau)}: \ (n_1,\ldots,n_s)=a+b\big\}  \leq \min_{S\subseteq[s]}\Big\{\Big(\sum_{j\in S} n_j^{q-1} \Big)^{\frac{1}{q}}+\Big(\sum_{j\notin S} n_j\Big)^{\frac12}\Big\},
\end{equation}
where $q=\frac{p}{p-1}$ and the inequality follows by restricting to vectors with $a_j = n_j {\bf 1}_{j\in S}$ and $b_j = n_j {\bf 1}_{j\notin S}$. For the converse inequality, consider an optimal decomposition $(n_1,\ldots,n_s)=a+b$ and denote by $S=\{j: \ |a_j|\geq |b_j|\}$. Then,  we have $n_j = |a_j+b_j| \leq 2|a_j|$ for $j\in S$ and $n_j \leq 2|b_j|$ for $j\notin S$. Therefore,
\begin{equation}
\Big(\sum_{j\in S} n_j^{q-1} \Big)^{\frac1q}+\Big(\sum_{j\notin S} n_j\Big)^{\frac12} \leq \sqrt2\big(\|a\|_{\ell_q(\tau)} + \|b\|_{\ell_2(\tau)}\big). 
\end{equation}
For the distortion upper bound, fix a subset $S\subseteq[s]$ and, for a point $z\in Z$, notice that
\begin{equation}
\begin{split}
\|z\|_Z = \sum_{j\in S} \|z_j\|_{\ell_\infty^{n_j}} + \sum_{j\notin S} \|z_j\|_{\ell_\infty^{n_j}}& \leq \Big(\sum_{j\in S} n_j^{q-1} \Big)^{\frac{1}{q}} \Bigg( \sum_{j \in S} \frac{\|z_j\|^p_{\ell_\infty^{n_j}}}{n_j} \Bigg)^{\frac1p} + \Big(\sum_{j\notin S} n_j \Big)^{\frac{1}{2}} \Bigg( \sum_{j \notin S} \frac{\|z_j\|^2_{\ell_\infty^{n_j}}}{n_j} \Bigg)^{\frac12}
\\ & \leq \Big(\sum_{j\in S} n_j^{q-1} \Big)^{\frac{1}{q}} \Bigg( \sum_{j \in S} \frac{\|z_j\|^p_{\ell_p^{n_j}}}{n_j} \Bigg)^{\frac1p} + \Big(\sum_{j\notin S} n_j \Big)^{\frac{1}{2}} \Bigg( \sum_{j \notin S} \frac{\|z_j\|^2_{\ell_2^{n_j}}}{n_j} \Bigg)^{\frac12} 
\\ & \leq \Big(\sum_{j\in S} n_j^{q-1} \Big)^{\frac{1}{q}} \Bigg( \sum_{j \in S} \|z_j\|^p_{\ell_\infty^{n_j}} \Bigg)^{\frac1p} + \Big(\sum_{j\notin S} n_j \Big)^{\frac{1}{2}} \Bigg( \sum_{j \notin S}\|z_j\|^2_{\ell_\infty^{n_j}} \Bigg)^{\frac12} 
\\ & \leq \Bigg( \Big(\sum_{j\in S} n_j^{q-1} \Big)^{\frac{1}{q}}+\Big(\sum_{j\notin S} n_j\Big)^{\frac12} \Bigg) \ \|z\|_Z.
\end{split}
\end{equation}
Hence the identity map $\msf{id}:Z\to \big( \bigoplus_{j=1}^s \ell_p^{n_j}\big)_{\ell_p(\tau)} \oplus \big( \bigoplus_{j=1}^s \ell_2^{n_j}\big)_{\ell_2(\tau)} \subset L_p$ has the required distortion.
\end{proof} 


\printbibliography

@article{GG71,
 author = {Garling, D. J. H. and Gordon, Y.},
 title = {Relations between some constants associated with finite dimensional {Banach} spaces},
 fjournal = {Israel Journal of Mathematics},
 journal = {Isr. J. Math.},
 issn = {0021-2172},
 volume = {9},
 pages = {346--361},
 year = {1971},
 language = {English},
 doi = {10.1007/BF02771685},
 zbMATH = {3336220},
 Zbl = {0212.14203}
}

@article{GKM66a,
  author   = {Gurarii, V. I. and Kadec, M. I. and Macaev, V. I.},
  title    = {On distances between finite-dimensional analogues of the
              {$L_p$}-spaces},
  journal  = {Mat. Sb. (N.S.)},
  volume   = {70(112)},
  number   = {4},
  pages    = {481--489},
  year     = {1966},
  language = {russian},
  url      = {http://mi.mathnet.ru/sm4237},
}

@article{GKM66b,
  author   = {Gurarii, V. I. and Kadec, M. I. and Macaev, V. I.},
  title    = {Dependence of certain properties of {M}inkowski spaces on
              asymmetry},
  journal  = {Mat. Sb. (N.S.)},
  volume   = {71(113)},
  number   = {1},
  pages    = {24--29},
  year     = {1966},
  language = {russian},
  url      = {http://mi.mathnet.ru/sm4247},
}

@article{BG81,
 author = {Benyamini, Y. and Gordon, Y.},
 title = {Random factorization of operators between {Banach} spaces},
 fjournal = {Journal d'Analyse Math{\'e}matique},
 journal = {J. Anal. Math.},
 issn = {0021-7670},
 volume = {39},
 pages = {45--74},
 year = {1981},
 language = {English},
 doi = {10.1007/BF02803330},
 zbMATH = {3743924},
 Zbl = {0474.47010}
}

@book{BL00,
 author = {Benyamini, Yoav and Lindenstrauss, Joram},
 title = {Geometric nonlinear functional analysis. {Volume} 1},
 fseries = {Colloquium Publications. American Mathematical Society},
 series = {Colloq. Publ., Am. Math. Soc.},
 issn = {0065-9258},
 volume = {48},
 isbn = {0-8218-0835-4},
 year = {2000},
 publisher = {Providence, RI: American Mathematical Society (AMS)},
 language = {English},
 zbMATH = {1404748},
 Zbl = {0946.46002}
}

@Book{TJ89,
  author    = {Tomczak-Jaegermann, Nicole},
  publisher = {Harlow: Longman Scientific \& Technical; New York: John Wiley \& Sons, Inc.},
  title     = {Banach-{Mazur} distances and finite-dimensional operator ideals},
  year      = {1989},
  isbn      = {0-582-01374-7; 0-470-20982-8},
  series    = {Pitman Monogr. Surv. Pure Appl. Math.},
  volume    = {38},
  fseries   = {Pitman Monographs and Surveys in Pure and Applied Mathematics},
  issn      = {0269-3666},
  language  = {English},
  zbl       = {0721.46004},
  zbmath    = {194266},
}

@article {Nao12,
    AUTHOR = {Naor, Assaf},
     TITLE = {An introduction to the {R}ibe program},
   JOURNAL = {Jpn. J. Math.},
  FJOURNAL = {Japanese Journal of Mathematics},
    VOLUME = {7},
      YEAR = {2012},
    NUMBER = {2},
     PAGES = {167--233},
      ISSN = {0289-2316,1861-3624},
   MRCLASS = {46-02 (46B07 46B80 46B85)},
  MRNUMBER = {2995229},
       DOI = {10.1007/s11537-012-1222-7},
       URL = {https://doi-org.ezproxy.math.cnrs.fr/10.1007/s11537-012-1222-7},
}

@incollection {Bal13,
    AUTHOR = {Ball, Keith},
     TITLE = {The {R}ibe programme},
      NOTE = {S\'eminaire Bourbaki. Vol. 2011/2012. Expos\'es 1043--1058},
   JOURNAL = {Ast\'erisque},
  FJOURNAL = {Ast\'erisque},
    NUMBER = {352},
      YEAR = {2013},
     PAGES = {Exp. No. 1047, viii, 147--159},
      ISSN = {0303-1179,2492-5926},
      ISBN = {978-2-85629-371-3},
   MRCLASS = {46B85 (46B07 60G46)},
  MRNUMBER = {3087345},
MRREVIEWER = {Jes\'us\ A.\ Jaramillo},
}

@article {BJ16,
    AUTHOR = {Baudier, Florent P. and Johnson, William B.},
     TITLE = {{\it {M}etric embeddings: bilipschitz and coarse embeddings
              into {B}anach spaces} [book review of {MR}3114782]},
   JOURNAL = {Bull. Amer. Math. Soc. (N.S.)},
  FJOURNAL = {American Mathematical Society. Bulletin. New Series},
    VOLUME = {53},
      YEAR = {2016},
    NUMBER = {3},
     PAGES = {495--506},
      ISSN = {0273-0979,1088-9485},
   MRCLASS = {00A17},
  MRNUMBER = {3497795},
       DOI = {10.1090/bull/1523},
       URL = {https://doi-org.ezproxy.math.cnrs.fr/10.1090/bull/1523},
}

@inproceedings {Nao18,
    AUTHOR = {Naor, Assaf},
     TITLE = {Metric dimension reduction: a snapshot of the {R}ibe program},
 BOOKTITLE = {Proceedings of the {I}nternational {C}ongress of
              {M}athematicians---{R}io de {J}aneiro 2018. {V}ol. {I}.
              {P}lenary lectures},
     PAGES = {759--837},
 PUBLISHER = {World Sci. Publ., Hackensack, NJ},
      YEAR = {2018},
      ISBN = {978-981-3272-90-3; 978-981-3272-87-3},
   MRCLASS = {46B85},
  MRNUMBER = {3966745},
MRREVIEWER = {Muhammad\ Asad\ Zaighum},
}

@incollection {Esk22,
    AUTHOR = {Eskenazis, Alexandros},
     TITLE = {Average distortion embeddings, nonlinear spectral gaps, and a
              metric {J}ohn theorem [{\it after} {A}ssaf {N}aor]},
      NOTE = {S\'eminaire Bourbaki. Vol. 2021/2022. Expos\'es 1181--1196},
   JOURNAL = {Ast\'erisque},
  FJOURNAL = {Ast\'erisque},
    NUMBER = {438},
      YEAR = {2022},
     PAGES = {Exp. No. 1188, 295--333},
      ISSN = {0303-1179,2492-5926},
      ISBN = {978-2-85629-968-5},
   MRCLASS = {46-02 (46B04 46B09 46B20 46B85)},
  MRNUMBER = {4576020},
MRREVIEWER = {Anthony\ Ross\ Weston},
       DOI = {10.24033/ast.1189},
       URL = {https://doi-org.ezproxy.math.cnrs.fr/10.24033/ast.1189},
}

@book {Ost13,
    AUTHOR = {Ostrovskii, Mikhail I.},
     TITLE = {Metric embeddings},
    SERIES = {De Gruyter Studies in Mathematics},
    VOLUME = {49},
      NOTE = {Bilipschitz and coarse embeddings into Banach spaces},
 PUBLISHER = {De Gruyter, Berlin},
      YEAR = {2013},
     PAGES = {xii+372},
      ISBN = {978-3-11-026340-4; 978-3-11-026401-2},
   MRCLASS = {46-01 (46-02 46B20 46B85)},
  MRNUMBER = {3114782},
MRREVIEWER = {Florent\ Baudier},
       DOI = {10.1515/9783110264012},
       URL = {https://doi-org.ezproxy.math.cnrs.fr/10.1515/9783110264012},
}

@incollection {Ost16,
    AUTHOR = {Ostrovskii, Mikhail I.},
     TITLE = {Metric characterizations of some classes of {B}anach spaces},
 BOOKTITLE = {Harmonic analysis, partial differential equations, complex
              analysis, {B}anach spaces, and operator theory. {V}ol. 1},
    SERIES = {Assoc. Women Math. Ser.},
    VOLUME = {4},
     PAGES = {307--347},
 PUBLISHER = {Springer, [Cham]},
      YEAR = {2016},
      ISBN = {978-3-319-30961-3; 978-3-319-30959-0},
   MRCLASS = {46B85 (05C12 30L05 46B07 46B22)},
  MRNUMBER = {3627726},
MRREVIEWER = {El\'oi\ M.\ Galego},
       DOI = {10.1007/978-3-319-30961-3\_15},
       URL = {https://doi-org.ezproxy.math.cnrs.fr/10.1007/978-3-319-30961-3_15},
}

@unpublished {BE26,
   AUTHOR = {Baudier, Florent and Eskenazis, Alexandros},
   TITLE = {Metric invariants in the {R}ibe and {K}alton programs, and beyond},
   year = 2026,
   note = {Preprint},
}

@article {MP76,
    AUTHOR = {Maurey, Bernard and Pisier, Gilles},
     TITLE = {S\'eries de variables al\'eatoires vectorielles
              ind\'ependantes et propri\'et\'es g\'eom\'etriques des espaces
              de {B}anach},
   JOURNAL = {Studia Math.},
  FJOURNAL = {Polska Akademia Nauk. Instytut Matematyczny. Studia
              Mathematica},
    VOLUME = {58},
      YEAR = {1976},
    NUMBER = {1},
     PAGES = {45--90},
      ISSN = {0039-3223,1730-6337},
   MRCLASS = {60B05 (46B05)},
  MRNUMBER = {443015},
MRREVIEWER = {J.\ Hoffmann-J\o rgensen},
       DOI = {10.4064/sm-58-1-45-90},
       URL = {https://doi-org.ezproxy.math.cnrs.fr/10.4064/sm-58-1-45-90},
}

@article {BMW86,
    AUTHOR = {Bourgain, Jean and Milman, Vitali and Wolfson, Haim},
     TITLE = {On type of metric spaces},
   JOURNAL = {Trans. Amer. Math. Soc.},
  FJOURNAL = {Transactions of the American Mathematical Society},
    VOLUME = {294},
      YEAR = {1986},
    NUMBER = {1},
     PAGES = {295--317},
      ISSN = {0002-9947,1088-6850},
   MRCLASS = {46B99 (46G99 54E35 58C99)},
  MRNUMBER = {819949},
MRREVIEWER = {Gilles\ Pisier},
       DOI = {10.2307/2000132},
       URL = {https://doi-org.ezproxy.math.cnrs.fr/10.2307/2000132},
}

@incollection {Pis86,
    AUTHOR = {Pisier, Gilles},
     TITLE = {Probabilistic methods in the geometry of {B}anach spaces},
 BOOKTITLE = {Probability and analysis ({V}arenna, 1985)},
    SERIES = {Lecture Notes in Math.},
    VOLUME = {1206},
     PAGES = {167--241},
 PUBLISHER = {Springer, Berlin},
      YEAR = {1986},
      ISBN = {3-540-16787-0},
   MRCLASS = {46B20 (60B05 60E15)},
  MRNUMBER = {864714},
MRREVIEWER = {Jerzy\ Szulga},
       DOI = {10.1007/BFb0076302},
       URL = {https://doi-org.ezproxy.math.cnrs.fr/10.1007/BFb0076302},
}

@article {MN07,
    AUTHOR = {Mendel, Manor and Naor, Assaf},
     TITLE = {Scaled {E}nflo type is equivalent to {R}ademacher type},
   JOURNAL = {Bull. Lond. Math. Soc.},
  FJOURNAL = {Bulletin of the London Mathematical Society},
    VOLUME = {39},
      YEAR = {2007},
    NUMBER = {3},
     PAGES = {493--498},
      ISSN = {0024-6093,1469-2120},
   MRCLASS = {46B20},
  MRNUMBER = {2331580},
MRREVIEWER = {Vania\ D.\ Mascioni},
       DOI = {10.1112/blms/bdm016},
       URL = {https://doi-org.ezproxy.math.cnrs.fr/10.1112/blms/bdm016},
}

@article {MN08,
    AUTHOR = {Mendel, Manor and Naor, Assaf},
     TITLE = {Metric cotype},
   JOURNAL = {Ann. of Math. (2)},
  FJOURNAL = {Annals of Mathematics. Second Series},
    VOLUME = {168},
      YEAR = {2008},
    NUMBER = {1},
     PAGES = {247--298},
      ISSN = {0003-486X,1939-8980},
   MRCLASS = {46B07 (05C12 46B20 54E35 90C27)},
  MRNUMBER = {2415403},
MRREVIEWER = {Mikhail\ Ostrovskii},
       DOI = {10.4007/annals.2008.168.247},
       URL = {https://doi-org.ezproxy.math.cnrs.fr/10.4007/annals.2008.168.247},
}

@article {LNP09,
    AUTHOR = {Lee, James R. and Naor, Assaf and Peres, Yuval},
     TITLE = {Trees and {M}arkov convexity},
   JOURNAL = {Geom. Funct. Anal.},
  FJOURNAL = {Geometric and Functional Analysis},
    VOLUME = {18},
      YEAR = {2009},
    NUMBER = {5},
     PAGES = {1609--1659},
      ISSN = {1016-443X,1420-8970},
   MRCLASS = {05C05 (05C12 51F99 60B99)},
  MRNUMBER = {2481738},
       DOI = {10.1007/s00039-008-0689-0},
       URL = {https://doi-org.ezproxy.math.cnrs.fr/10.1007/s00039-008-0689-0},
}

@unpublished {EMN26,
   AUTHOR = {Eskenazis, Alexandros and Mendel, Manor and Naor, Assaf},
   TITLE = {Diamond convexity: a bifurcation in the {R}ibe program},
   year = 2026,
   note = {Preprint},
}

@article {NS16-KS,
    AUTHOR = {Naor, Assaf and Schechtman, Gideon},
     TITLE = {Pythagorean powers of hypercubes},
   JOURNAL = {Ann. Inst. Fourier (Grenoble)},
  FJOURNAL = {Universit\'e{} de Grenoble. Annales de l'Institut Fourier},
    VOLUME = {66},
      YEAR = {2016},
    NUMBER = {3},
     PAGES = {1093--1116},
      ISSN = {0373-0956,1777-5310},
   MRCLASS = {46B85},
  MRNUMBER = {3494167},
MRREVIEWER = {Damian\ Sawicki},
       DOI = {10.5802/aif.3032},
       URL = {https://doi-org.ezproxy.math.cnrs.fr/10.5802/aif.3032},
}

@article {NS16-Xp,
    AUTHOR = {Naor, Assaf and Schechtman, Gideon},
     TITLE = {Metric {$X_p$} inequalities},
   JOURNAL = {Forum Math. Pi},
  FJOURNAL = {Forum of Mathematics. Pi},
    VOLUME = {4},
      YEAR = {2016},
     PAGES = {e3, 81},
      ISSN = {2050-5086},
   MRCLASS = {46B80 (46B25 46B85 47B10)},
  MRNUMBER = {3456183},
MRREVIEWER = {Anton\'in\ Proch\'azka},
       DOI = {10.1017/fmp.2016.1},
       URL = {https://doi-org.ezproxy.math.cnrs.fr/10.1017/fmp.2016.1},
}

@unpublished {EN26,
   AUTHOR = {Eskenazis, Alexandros and Naor, Assaf},
   TITLE = {Metric smoothness},
   year = 2026,
   note = {Preprint},
}

@unpublished {NS26,
   AUTHOR = {Naor, Assaf and Schechtman, Gideon},
   TITLE = {Obstructions to metric embeddings of {S}chatten classes},
   year = 2026,
   note = {Preprint},
}

@article {KS85,
    AUTHOR = {Kwapie\'n, Stanis\l aw and Sch\"utt, Carsten},
     TITLE = {Some combinatorial and probabilistic inequalities and their
              application to {B}anach space theory},
   JOURNAL = {Studia Math.},
  FJOURNAL = {Polska Akademia Nauk. Instytut Matematyczny. Studia
              Mathematica},
    VOLUME = {82},
      YEAR = {1985},
    NUMBER = {1},
     PAGES = {91--106},
      ISSN = {0039-3223,1730-6337},
   MRCLASS = {46B20 (46E30)},
  MRNUMBER = {809774},
MRREVIEWER = {Yehoram\ Gordon},
       DOI = {10.4064/sm-82-1-91-106},
       URL = {https://doi-org.ezproxy.math.cnrs.fr/10.4064/sm-82-1-91-106},
}

@article {KS89,
    AUTHOR = {Kwapie\'n, Stanis\l aw and Sch\"utt, Carsten},
     TITLE = {Some combinatorial and probabilistic inequalities and their
              application to {B}anach space theory. {II}},
   JOURNAL = {Studia Math.},
  FJOURNAL = {Polska Akademia Nauk. Instytut Matematyczny. Studia
              Mathematica},
    VOLUME = {95},
      YEAR = {1989},
    NUMBER = {2},
     PAGES = {141--154},
      ISSN = {0039-3223,1730-6337},
   MRCLASS = {46B20 (46B09)},
  MRNUMBER = {1038501},
MRREVIEWER = {Yehoram\ Gordon},
       DOI = {10.4064/sm-95-2-141-154},
       URL = {https://doi-org.ezproxy.math.cnrs.fr/10.4064/sm-95-2-141-154},
}

@book{AK16,
  author    = {Albiac, Fernando and Kalton, Nigel J.},
  title     = {Topics in {B}anach Space Theory},
  edition   = {Second},
  series    = {Graduate Texts in Mathematics},
  volume    = {233},
  note      = {With a foreword by Gilles Godefroy},
  publisher = {Springer, [Cham]},
  year      = {2016},
  pages     = {xx+508},
  isbn      = {978-3-319-31555-3},
  doi       = {10.1007/978-3-319-31557-7},
}

@article {Enf69a,
    AUTHOR = {Enflo, Per},
     TITLE = {On the nonexistence of uniform homeomorphisms between
              {$L\sb{p}$}-spaces},
   JOURNAL = {Ark. Mat.},
  FJOURNAL = {Arkiv f\"or Matematik},
    VOLUME = {8},
      YEAR = {1969},
     PAGES = {103--105},
      ISSN = {0004-2080,1871-2487},
   MRCLASS = {46.35},
  MRNUMBER = {271719},
MRREVIEWER = {Joram\ Lindenstrauss},
       DOI = {10.1007/BF02589549},
       URL = {https://doi-org.ezproxy.math.cnrs.fr/10.1007/BF02589549},
}

@article {Enf69b,
    AUTHOR = {Enflo, Per},
     TITLE = {On a problem of {S}mirnov},
   JOURNAL = {Ark. Mat.},
  FJOURNAL = {Arkiv f\"or Matematik},
    VOLUME = {8},
      YEAR = {1969},
     PAGES = {107--109},
      ISSN = {0004-2080,1871-2487},
   MRCLASS = {54E35 (46E99)},
  MRNUMBER = {415576},
       DOI = {10.1007/BF02589550},
       URL = {https://doi-org.ezproxy.math.cnrs.fr/10.1007/BF02589550},
}

@article {Enf70,
    AUTHOR = {Enflo, Per},
     TITLE = {Uniform structures and square roots in topological groups.
              {I}, {II}},
   JOURNAL = {Israel J. Math.},
  FJOURNAL = {Israel Journal of Mathematics},
    VOLUME = {8},
      YEAR = {1970},
     PAGES = {230--252; ibid. 8 (1970), 253--272},
      ISSN = {0021-2172},
   MRCLASS = {22.10},
  MRNUMBER = {263969},
MRREVIEWER = {K.\ H.\ Hofmann},
       DOI = {10.1007/bf02771561},
       URL = {https://doi-org.ezproxy.math.cnrs.fr/10.1007/bf02771561},
}

@incollection {Enf76,
    AUTHOR = {Enflo, Per},
     TITLE = {Uniform homeomorphisms between {B}anach spaces},
 BOOKTITLE = {S\'eminaire {M}aurey-{S}chwartz (1975--1976): {E}spaces
              {$L^p$}, applications radonifiantes et g\'eom\'etrie des
              espaces de {B}anach},
     PAGES = {Exp. No. 18, 7},
 PUBLISHER = {\'Ecole Polytech., Palaiseau},
      YEAR = {1976},
   MRCLASS = {46B05},
  MRNUMBER = {477709},
MRREVIEWER = {T.\ Figiel},
}

@article {Gro83,
    AUTHOR = {Gromov, Mikhael},
     TITLE = {Filling {R}iemannian manifolds},
   JOURNAL = {J. Differential Geom.},
  FJOURNAL = {Journal of Differential Geometry},
    VOLUME = {18},
      YEAR = {1983},
    NUMBER = {1},
     PAGES = {1--147},
      ISSN = {0022-040X,1945-743X},
   MRCLASS = {53C20 (53C21 57R99)},
  MRNUMBER = {697984},
MRREVIEWER = {Yu.\ Burago},
       URL = {http://projecteuclid.org.ezproxy.math.cnrs.fr/euclid.jdg/1214509283},
}

@article {IvHV20,
    AUTHOR = {Ivanisvili, Paata and van Handel, Ramon and Volberg,
              Alexander},
     TITLE = {Rademacher type and {E}nflo type coincide},
   JOURNAL = {Ann. of Math. (2)},
  FJOURNAL = {Annals of Mathematics. Second Series},
    VOLUME = {192},
      YEAR = {2020},
    NUMBER = {2},
     PAGES = {665--678},
      ISSN = {0003-486X,1939-8980},
   MRCLASS = {46B09 (46B07 60E15)},
  MRNUMBER = {4151086},
MRREVIEWER = {El\'oi\ M.\ Galego},
       DOI = {10.4007/annals.2020.192.2.8},
       URL = {https://doi-org.ezproxy.math.cnrs.fr/10.4007/annals.2020.192.2.8},
}

@article {GMN11,
    AUTHOR = {Giladi, Ohad and Mendel, Manor and Naor, Assaf},
     TITLE = {Improved bounds in the metric cotype inequality for {B}anach
              spaces},
   JOURNAL = {J. Funct. Anal.},
  FJOURNAL = {Journal of Functional Analysis},
    VOLUME = {260},
      YEAR = {2011},
    NUMBER = {1},
     PAGES = {164--194},
      ISSN = {0022-1236,1096-0783},
   MRCLASS = {46B07 (46B09 46B20)},
  MRNUMBER = {2733575},
MRREVIEWER = {Mark\ C.\ Veraar},
       DOI = {10.1016/j.jfa.2010.08.015},
       URL = {https://doi-org.ezproxy.math.cnrs.fr/10.1016/j.jfa.2010.08.015},
}

@article{RS88,
 author = {Raynaud, Y. and Sch{\"u}tt, C.},
 title = {Some results on symmetric subspaces of {{\(L_ 1\)}}},
 fjournal = {Studia Mathematica},
 journal = {Stud. Math.},
 issn = {0039-3223},
 volume = {89},
 number = {1},
 pages = {27--35},
 year = {1988},
 language = {English},
 doi = {10.4064/sm-89-1-27-35},
 url = {https://eudml.org/doc/218834},
 zbMATH = {4078004},
 Zbl = {0659.46022}
}

@article{Ray85a,
 author = {Raynaud, Yves},
 title = {Sous-espaces {{\(\ell ^ r\)}} et g{\'e}om{\'e}trie des espaces {{\(L^ p(L^ q)\)}} et {{\(L^{\phi}\)}}. {{\((\ell ^ r\)}} subspaces and geometry of spaces {{\(L_ p\)}} {{\((L_ q)\)}} and {{\(L^{\phi})\)}}},
 fjournal = {Comptes Rendus de l'Acad{\'e}mie des Sciences. S{\'e}rie I},
 journal = {C. R. Acad. Sci., Paris, S{\'e}r. I},
 issn = {0764-4442},
 volume = {301},
 pages = {299--302},
 year = {1985},
 language = {French},
 zbMATH = {3935729},
 Zbl = {0584.46012}
}

@misc{Ray85b,
 author = {Raynaud, Yves},
 title = {Sur les sous-espaces de {{\(L^ p(L^ q)\)}}. ({On} subspaces of {{\(L^ p(L^ q))\)}}},
 year = {1985},
 language = {French},
 howpublished = {S{\'e}min. d'analyse fonctionnelle, {Paris} 1984/1985, {Publ}. {Math}. {Univ}. {Paris} {VII} 26, 49-71 (1985).},
 zbMATH = {4042555},
 Zbl = {0639.46024}
}

@article{Ray92,
 author = {Raynaud, Yves},
 title = {A note on symmetric basic sequences in {{\(L_ p(L_ q)\)}}},
 fjournal = {Mathematical Proceedings of the Cambridge Philosophical Society},
 journal = {Math. Proc. Camb. Philos. Soc.},
 issn = {0305-0041},
 volume = {112},
 number = {1},
 pages = {183--194},
 year = {1992},
 language = {English},
 doi = {10.1017/S0305004100070869},
 zbMATH = {167914},
 Zbl = {0801.46030}
}

@article{AB26,
 author = {Ansorena, Jos{\'e} L. and Bello, Glenier},
 title = {Mutually non isomorphic mixed-norm {Lebesgue} spaces},
 fjournal = {Journal of Functional Analysis},
 journal = {J. Funct. Anal.},
 issn = {0022-1236},
 volume = {290},
 number = {9},
 pages = {31},
 note = {Id/No 111384},
 year = {2026},
 language = {English},
 doi = {10.1016/j.jfa.2026.111384},
 zbMATH = {8166768}
}

@article{CM11,
 author = {Cembranos, Pilar and Mendoza, Jos{\'e}},
 title = {On the mutually non isomorphic {{\(\ell _{p}(\ell _{q})\)}} spaces},
 fjournal = {Mathematische Nachrichten},
 journal = {Math. Nachr.},
 issn = {0025-584X},
 volume = {284},
 number = {16},
 pages = {2013--2023},
 year = {2011},
 language = {English},
 doi = {10.1002/mana.201010056},
 zbMATH = {5971972},
 Zbl = {1234.46007}
}

@article{AA15,
 author = {Albiac, Fernando and Ansorena, Jos{\'e} Luis},
 title = {On the mutually non isomorphic {{\(\ell_p(\ell_q)\)}} spaces. {II}},
 fjournal = {Mathematische Nachrichten},
 journal = {Math. Nachr.},
 issn = {0025-584X},
 volume = {288},
 number = {1},
 pages = {5--9},
 year = {2015},
 language = {English},
 doi = {10.1002/mana.201300161},
 zbMATH = {6405079},
 Zbl = {1327.46004}
}

@article{HR07,
 author = {Henson, C. Ward and Raynaud, Yves},
 title = {On the theory of {{\(L_p (L_q)\)}}-{Banach} lattices},
 fjournal = {Positivity},
 journal = {Positivity},
 issn = {1385-1292},
 volume = {11},
 number = {2},
 pages = {201--230},
 year = {2007},
 language = {English},
 doi = {10.1007/s11117-006-2023-0},
 zbMATH = {5162441},
 Zbl = {1130.46007}
}

@article{KV17,
 author = {Kempka, Henning and Vybiral, Jan},
 title = {Volumes of unit balls of mixed sequence spaces},
 fjournal = {Mathematische Nachrichten},
 journal = {Math. Nachr.},
 issn = {0025-584X},
 volume = {290},
 number = {8-9},
 pages = {1317--1327},
 year = {2017},
 language = {English},
 doi = {10.1002/mana.201500414},
 zbMATH = {6745512},
 Zbl = {1367.26027}
}

@article{Sch82,
 author = {Sch\"utt, Carsten},
 title = {On the volume of unit balls in {Banach} spaces},
 fjournal = {Compositio Mathematica},
 journal = {Compos. Math.},
 issn = {0010-437X},
 volume = {47},
 pages = {393--407},
 year = {1982},
 language = {English},
 url = {https://eudml.org/doc/89581},
 zbMATH = {3749644},
 Zbl = {0477.46023}
}

@article {Ros70,
    AUTHOR = {Rosenthal, Haskell P.},
     TITLE = {On the subspaces of {$L\sp{p}$} {$(p>2)$} spanned by sequences
              of independent random variables},
   JOURNAL = {Israel J. Math.},
  FJOURNAL = {Israel Journal of Mathematics},
    VOLUME = {8},
      YEAR = {1970},
     PAGES = {273--303},
      ISSN = {0021-2172},
   MRCLASS = {46.35},
  MRNUMBER = {271721},
MRREVIEWER = {A.\ Pietsch},
       DOI = {10.1007/BF02771562},
       URL = {https://doi-org.ezproxy.math.cnrs.fr/10.1007/BF02771562},
}

@article {LP98,
    AUTHOR = {Lust-Piquard, Fran\c coise},
     TITLE = {Riesz transforms associated with the number operator on the
              {W}alsh system and the fermions},
   JOURNAL = {J. Funct. Anal.},
  FJOURNAL = {Journal of Functional Analysis},
    VOLUME = {155},
      YEAR = {1998},
    NUMBER = {1},
     PAGES = {263--285},
      ISSN = {0022-1236,1096-0783},
   MRCLASS = {81S05 (42C10 46N50 47A30 47N50)},
  MRNUMBER = {1623158},
MRREVIEWER = {Fumio\ Hiai},
       DOI = {10.1006/jfan.1997.3217},
       URL = {https://doi-org.ezproxy.math.cnrs.fr/10.1006/jfan.1997.3217},
}

@article {BELP08,
    AUTHOR = {Efraim, L. Ben and Lust-Piquard, F.},
     TITLE = {Poincar\'e{} type inequalities on the discrete cube and in the
              {CAR} algebra},
   JOURNAL = {Probab. Theory Related Fields},
  FJOURNAL = {Probability Theory and Related Fields},
    VOLUME = {141},
      YEAR = {2008},
    NUMBER = {3-4},
     PAGES = {569--602},
      ISSN = {0178-8051,1432-2064},
   MRCLASS = {46L51 (43A70 46B99 46E30 46N30 60E15)},
  MRNUMBER = {2391165},
       DOI = {10.1007/s00440-007-0094-x},
       URL = {https://doi-org.ezproxy.math.cnrs.fr/10.1007/s00440-007-0094-x},
}

@article {FJS88,
    AUTHOR = {Figiel, T. and Johnson, W. B. and Schechtman, G.},
     TITLE = {Random sign embeddings from {$l^n_r,\;2<r<\infty$}},
   JOURNAL = {Proc. Amer. Math. Soc.},
  FJOURNAL = {Proceedings of the American Mathematical Society},
    VOLUME = {102},
      YEAR = {1988},
    NUMBER = {1},
     PAGES = {102--106},
      ISSN = {0002-9939,1088-6826},
   MRCLASS = {46B25 (47B10 47B37 47D30)},
  MRNUMBER = {915724},
       DOI = {10.2307/2046039},
       URL = {https://doi-org.ezproxy.math.cnrs.fr/10.2307/2046039},
}

@article {GPP80,
    AUTHOR = {Gluskin, E. D. and Pietsch, A. and Puhl, J.},
     TITLE = {A generalization of {K}hintchine's inequality and its
              application in the theory of operator ideals},
   JOURNAL = {Studia Math.},
  FJOURNAL = {Polska Akademia Nauk. Instytut Matematyczny. Studia
              Mathematica},
    VOLUME = {67},
      YEAR = {1980},
    NUMBER = {2},
     PAGES = {149--155},
      ISSN = {0039-3223,1730-6337},
   MRCLASS = {47B10 (47D30)},
  MRNUMBER = {583295},
MRREVIEWER = {Bernd\ Rosenberger},
       DOI = {10.4064/sm-67-2-149-155},
       URL = {https://doi-org.ezproxy.math.cnrs.fr/10.4064/sm-67-2-149-155},
}

@article {JMST79,
    AUTHOR = {Johnson, W. B. and Maurey, B. and Schechtman, G. and Tzafriri,
              L.},
     TITLE = {Symmetric structures in {B}anach spaces},
   JOURNAL = {Mem. Amer. Math. Soc.},
  FJOURNAL = {Memoirs of the American Mathematical Society},
    VOLUME = {19},
      YEAR = {1979},
    NUMBER = {217},
     PAGES = {v+298},
      ISSN = {0065-9266,1947-6221},
   MRCLASS = {46B25 (46E30 47B38)},
  MRNUMBER = {527010},
MRREVIEWER = {Z. Chanturia},
       DOI = {10.1090/memo/0217},
       URL = {https://doi-org.ezproxy.math.cnrs.fr/10.1090/memo/0217},
}

@article {JSZ85,
    AUTHOR = {Johnson, W. B. and Schechtman, G. and Zinn, J.},
     TITLE = {Best constants in moment inequalities for linear combinations
              of independent and exchangeable random variables},
   JOURNAL = {Ann. Probab.},
  FJOURNAL = {The Annals of Probability},
    VOLUME = {13},
      YEAR = {1985},
    NUMBER = {1},
     PAGES = {234--253},
      ISSN = {0091-1798,2168-894X},
   MRCLASS = {60E15 (60G50)},
  MRNUMBER = {770640},
MRREVIEWER = {Olav\ Kallenberg},
       URL =
              {http://links.jstor.org/sici?sici=0091-1798(198502)13:1<234:BCIMIF>2.0.CO;2-W&origin=MSN},
}

@Article{Nao16,
  author     = {Naor, Assaf},
  journal    = {Ann. of Math. (2)},
  title      = {Discrete {R}iesz transforms and sharp metric {$X_p$} inequalities},
  year       = {2016},
  issn       = {0003-486X,1939-8980},
  number     = {3},
  pages      = {991--1016},
  volume     = {184},
  doi        = {10.4007/annals.2016.184.3.9},
  fjournal   = {Annals of Mathematics. Second Series},
  mrclass    = {42C20 (43A32 46F12)},
  mrnumber   = {3549628},
  mrreviewer = {R.\ A.\ Zalik},
  url        = {https://doi.org/10.4007/annals.2016.184.3.9},
}

@Book{Pis16,
  author     = {Pisier, Gilles},
  publisher  = {Cambridge University Press, Cambridge},
  title      = {Martingales in {B}anach spaces},
  year       = {2016},
  isbn       = {978-1-107-13724-0},
  series     = {Cambridge Studies in Advanced Mathematics},
  volume     = {155},
  mrclass    = {46-02 (42B35 46B20 46E35 46L53 60G46)},
  mrnumber   = {3617459},
  mrreviewer = {Narcisse\ Randrianantoanina},
  pages      = {xxviii+561},
}

@Article{Pis75,
  author     = {Pisier, Gilles},
  journal    = {Israel J. Math.},
  title      = {Martingales with values in uniformly convex spaces},
  year       = {1975},
  issn       = {0021-2172},
  number     = {3-4},
  pages      = {326--350},
  volume     = {20},
  doi        = {10.1007/BF02760337},
  fjournal   = {Israel Journal of Mathematics},
  mrclass    = {46B10 (60G45)},
  mrnumber   = {394135},
  mrreviewer = {S.\ D.\ Chatterji},
  url        = {https://doi.org/10.1007/BF02760337},
}

@article {Sch38,
    AUTHOR = {Schoenberg, I. J.},
     TITLE = {Metric spaces and positive definite functions},
   JOURNAL = {Trans. Amer. Math. Soc.},
  FJOURNAL = {Transactions of the American Mathematical Society},
    VOLUME = {44},
      YEAR = {1938},
    NUMBER = {3},
     PAGES = {522--536},
      ISSN = {0002-9947},
   MRCLASS = {42A82 (43A35 46B99 54E35)},
  MRNUMBER = {1501980},
       DOI = {10.2307/1989894},
       URL = {https://doi.org/10.2307/1989894},
}

@article {BDCK66,
    AUTHOR = {Bretagnolle, J. and Dacunha-Castelle, D. and Krivine,
              J.-L.},
     TITLE = {Lois stables et espaces {$L^{p}$}},
   JOURNAL = {Ann. Inst. H. Poincar\'e Sect. B (N.S.)},
    VOLUME = {2},
      YEAR = {1965/1966},
     PAGES = {231--259},
   MRCLASS = {60.08},
  MRNUMBER = {0203757},
MRREVIEWER = {M. Lo\~A\"{\ }ve},
}

@article {BCL94,
    AUTHOR = {Ball, Keith and Carlen, Eric A. and Lieb, Elliott H.},
     TITLE = {Sharp uniform convexity and smoothness inequalities for trace
              norms},
   JOURNAL = {Invent. Math.},
  FJOURNAL = {Inventiones Mathematicae},
    VOLUME = {115},
      YEAR = {1994},
    NUMBER = {3},
     PAGES = {463--482},
      ISSN = {0020-9910,1432-1297},
   MRCLASS = {47B10 (46B28 46L99 47A30)},
  MRNUMBER = {1262940},
MRREVIEWER = {N.\ Tomczak-Jaegermann},
       DOI = {10.1007/BF01231769},
       URL = {https://doi-org.ezproxy.math.cnrs.fr/10.1007/BF01231769},
}

@article {Tom74,
    AUTHOR = {Tomczak-Jaegermann, Nicole},
     TITLE = {The moduli of smoothness and convexity and the {R}ademacher
              averages of trace classes {$S\sb{p}(1\leq p<\infty )$}},
   JOURNAL = {Studia Math.},
  FJOURNAL = {Polska Akademia Nauk. Instytut Matematyczny. Studia
              Mathematica},
    VOLUME = {50},
      YEAR = {1974},
     PAGES = {163--182},
      ISSN = {0039-3223,1730-6337},
   MRCLASS = {47B10 (46E30)},
  MRNUMBER = {355667},
MRREVIEWER = {E.\ Dubinsky},
}

@article{Ute85,
  author  = {Utev, Sergey A.},
  title   = {Extremal problems in moment inequalities},
  journal = {Trudy Inst. Mat. (Novosibirsk)},
  volume  = {5},
  year    = {1985},
  pages   = {56--75},
  note    = {Limit theorems of probability theory (in Russian)},
}

@article{IS97,
  author  = {Ibragimov, Rustam and Sharakhmetov, Shaturgun},
  title   = {On an exact constant for the {R}osenthal inequality},
  journal = {Teor. Veroyatnost. i Primenen.},
  volume  = {42},
  number  = {2},
  year    = {1997},
  pages   = {341--350},
  note    = {English translation in Theory Probab. Appl. \textbf{42} (1998), no. 2, 294--302},
}

@article{FHJSZ97,
  author  = {Figiel, Tadeusz and Hitczenko, Pawe{\l} and Johnson, William B. and Schechtman, Gideon and Zinn, Joel},
  title   = {Extremal properties of {R}ademacher functions with applications to the {K}hintchine and {R}osenthal inequalities},
  journal = {Trans. Amer. Math. Soc.},
  volume  = {349},
  number  = {3},
  year    = {1997},
  pages   = {997--1027},
  doi     = {10.1090/S0002-9947-97-01789-3},
}

@article{LP86,
  author  = {Lust-Piquard, Fran{\c{c}}oise},
  title   = {In{\'e}galit{\'e}s de {K}hintchine dans {$C_p$} {$(1<p<\infty)$}},
  journal = {C. R. Acad. Sci. Paris S{\'e}r. I Math.},
  volume  = {303},
  number  = {7},
  year    = {1986},
  pages   = {289--292},
}

@article{LPP91,
  author  = {Lust-Piquard, Fran{\c{c}}oise and Pisier, Gilles},
  title   = {Noncommutative {K}hintchine and {P}aley inequalities},
  journal = {Ark. Mat.},
  volume  = {29},
  number  = {2},
  year    = {1991},
  pages   = {241--260},
  doi     = {10.1007/BF02384340},
}

@article{Han56,
  author  = {Hanner, Olof},
  title   = {On the uniform convexity of {$L^p$} and {$l^p$}},
  journal = {Ark. Mat.},
  volume  = {3},
  number  = {3},
  year    = {1956},
  pages   = {239--244},
  doi     = {10.1007/BF02589410},
  mrnumber = {0077087},
}

@article {Lin63,
    AUTHOR = {Lindenstrauss, Joram},
     TITLE = {On the modulus of smoothness and divergent series in {B}anach
              spaces},
   JOURNAL = {Michigan Math. J.},
  FJOURNAL = {Michigan Mathematical Journal},
    VOLUME = {10},
      YEAR = {1963},
     PAGES = {241--252},
      ISSN = {0026-2285,1945-2365},
   MRCLASS = {46.10},
  MRNUMBER = {169061},
MRREVIEWER = {R.\ O'Neil},
       URL = {http://projecteuclid.org.ezproxy.math.cnrs.fr/euclid.mmj/1028998906},
}

@article{TJ74,
  author  = {Tomczak-Jaegermann, Nicole},
  title   = {The moduli of smoothness and convexity and the {R}ademacher averages of the trace classes {$S_p$} {$(1\leq p<\infty)$}},
  journal = {Studia Math.},
  volume  = {50},
  number  = {2},
  year    = {1974},
  pages   = {163--182},
  doi     = {10.4064/sm-50-2-163-182},
}

@book {Gar07,
    AUTHOR = {Garling, David John Haldane},
     TITLE = {Inequalities: a journey into linear analysis},
 PUBLISHER = {Cambridge University Press, Cambridge},
      YEAR = {2007},
     PAGES = {x+335},
      ISBN = {978-0-521-69973-0},
   MRCLASS = {46-02 (42B15 46Bxx 46C05 47B10 60-02 60E15 60G42)},
  MRNUMBER = {2343341},
MRREVIEWER = {Mark\ C.\ Veraar},
       DOI = {10.1017/CBO9780511755217},
       URL = {https://doi-org.ezproxy.math.cnrs.fr/10.1017/CBO9780511755217},
}

@article {Jam78,
    AUTHOR = {James, Robert C.},
     TITLE = {Nonreflexive spaces of type {$2$}},
   JOURNAL = {Israel J. Math.},
  FJOURNAL = {Israel Journal of Mathematics},
    VOLUME = {30},
      YEAR = {1978},
    NUMBER = {1-2},
     PAGES = {1--13},
      ISSN = {0021-2172},
   MRCLASS = {46B20},
  MRNUMBER = {508249},
MRREVIEWER = {Gilles\ Pisier},
       DOI = {10.1007/BF02760825},
       URL = {https://doi-org.ezproxy.math.cnrs.fr/10.1007/BF02760825},
}

@article {Kwa72,
    AUTHOR = {Kwapie\'n, Stanis{\l}aw},
     TITLE = {Isomorphic characterizations of inner product spaces by
              orthogonal series with vector valued coefficients},
   JOURNAL = {Studia Math.},
  FJOURNAL = {Polska Akademia Nauk. Instytut Matematyczny. Studia
              Mathematica},
    VOLUME = {44},
      YEAR = {1972},
     PAGES = {583--595},
      ISSN = {0039-3223,1730-6337},
   MRCLASS = {46C05 (46E30)},
  MRNUMBER = {341039},
MRREVIEWER = {J.\ A.\ van Casteren},
       DOI = {10.4064/sm-44-6-583-595},
       URL = {https://doi-org.ezproxy.math.cnrs.fr/10.4064/sm-44-6-583-595},
}

@unpublished {EN26-uniform,
   AUTHOR = {Eskenazis, Alexandros and Naor, Assaf},
   TITLE = {On coarse and uniform embeddings into $L_p$},
   year = 2026,
   note = {Preprint},
}

@book {Esk19,
    AUTHOR = {Eskenazis, Alexandros},
     TITLE = {Geometric {I}nequalities and {A}dvances in the {R}ibe
              {P}rogram},
      NOTE = {Thesis (Ph.D.)--Princeton University},
 PUBLISHER = {ProQuest LLC, Ann Arbor, MI},
      YEAR = {2019},
     PAGES = {399},
      ISBN = {978-1085-62771-9},
   MRCLASS = {99-05},
  MRNUMBER = {4035226},
       URL =
              {http://gateway.proquest.com/openurl?url_ver=Z39.88-2004&rft_val_fmt=info:ofi/fmt:kev:mtx:dissertation&res_dat=xri:pqm&rft_dat=xri:pqdiss:13878226},
}

@article{AMM85,
 author = {Aharoni, I. and Maurey, B. and Mityagin, B. S.},
 title = {Uniform embeddings of metric spaces and of {Banach} spaces into {Hilbert} spaces},
 fjournal = {Israel Journal of Mathematics},
 journal = {Isr. J. Math.},
 issn = {0021-2172},
 volume = {52},
 pages = {251--265},
 year = {1985},
 language = {English},
 doi = {10.1007/BF02786521},
 zbMATH = {3960262},
 Zbl = {0596.46010}
}

@article{Kal85,
 author = {Kalton, N. J.},
 title = {Banach spaces embedding into {{\(L_ 0\)}}},
 fjournal = {Israel Journal of Mathematics},
 journal = {Isr. J. Math.},
 issn = {0021-2172},
 volume = {52},
 pages = {305--319},
 year = {1985},
 language = {English},
 doi = {10.1007/BF02774083},
 zbMATH = {3979764},
 Zbl = {0606.46014}
}

@article{JMP18,
 author = {Junge, Marius and Mei, Tao and Parcet, Javier},
 title = {Noncommutative {Riesz} transforms -- dimension free bounds and {Fourier} multipliers},
 fjournal = {Journal of the European Mathematical Society (JEMS)},
 journal = {J. Eur. Math. Soc. (JEMS)},
 issn = {1435-9855},
 volume = {20},
 number = {3},
 pages = {529--595},
 year = {2018},
 language = {English},
 doi = {10.4171/JEMS/773},
 url = {hdl.handle.net/10261/255379},
 zbMATH = {6864130},
 Zbl = {1392.43002}
}

@article{CCP24,
 author = {Cano-M{\'a}rmol, Antonio Ismael and Conde-Alonso, Jos{\'e} M. and Parcet, Javier},
 title = {Trigonometric chaos and {{\(X_p\)}} inequalities. {I}: {Balanced} {Fourier} truncations over discrete groups},
 fjournal = {Analysis \& PDE},
 journal = {Anal. PDE},
 issn = {2157-5045},
 volume = {17},
 number = {7},
 pages = {2561--2584},
 year = {2024},
 language = {English},
 doi = {10.2140/apde.2024.17.2561},
 zbMATH = {7920260},
 Zbl = {1548.42011}
}

@article{CCP25,
 author = {Cano-M{\'a}rmol, Antonio Ismael and Conde-Alonso, Jos{\'e} M. and Parcet, Javier},
 title = {Trigonometric chaos and {{\(\mathrm{X}_p\)}} inequalities. {II}: {{\(\mathrm{X}_p\)}} inequalities in group von {Neumann} algebras},
 fjournal = {Illinois Journal of Mathematics},
 journal = {Ill. J. Math.},
 issn = {0019-2082},
 volume = {69},
 number = {1},
 pages = {23--41},
 year = {2025},
 language = {English},
 doi = {10.1215/00192082-11792693},
 url = {projecteuclid.org/journals/illinois-journal-of-mathematics/volume-69/issue-1/Trigonometric-chaos-and-Xp-inequalities-II-Xp-inequalities-in-group/10.1215/00192082-11792693.full},
 zbMATH = {8047431},
 Zbl = {1575.43001}
}

@article {Kad58,
    AUTHOR = {Kadec', M. \u{I}.},
     TITLE = {Linear dimension of the spaces {$L_{p}$} and {$l_{q}$}},
   JOURNAL = {Uspehi Mat. Nauk},
  FJOURNAL = {Akademiya Nauk SSSR i Moskovskoe Matematicheskoe Obshchestvo.
              Uspekhi Matematicheskikh Nauk},
    VOLUME = {13},
      YEAR = {1958},
    NUMBER = {6 (84)},
     PAGES = {95--98},
      ISSN = {0042-1316},
   MRCLASS = {46.00},
  MRNUMBER = {0101486},
MRREVIEWER = {M. Jerison},
}

@book {BL76,
    AUTHOR = {Bergh, J\"{o}ran and L\"{o}fstr\"{o}m, J\"{o}rgen},
     TITLE = {Interpolation spaces. {A}n introduction},
    SERIES = {Grundlehren der Mathematischen Wissenschaften},
    VOLUME = {No. 223},
 PUBLISHER = {Springer-Verlag, Berlin-New York},
      YEAR = {1976},
     PAGES = {x+207},
   MRCLASS = {46M35},
  MRNUMBER = {482275},
}

@unpublished {Men26,
   AUTHOR = {Mendel, Manor},
   TITLE = {Improved scaling in the metric cotype inequality},
   year = 2026,
   note = {Preprint available at \url{https://hexagonmath.org/2611.00209}},
}
\end{document}